\documentclass[12pt]{article}
\usepackage[hmargin={1.75truecm,2truecm},vmargin={2truecm,2truecm}]{geometry}
\usepackage[english]{babel}
\usepackage[utf8]{inputenc}
\usepackage{geometry}
\usepackage{multicol,float}
\usepackage{multirow}
\usepackage[breaklinks,colorlinks,citecolor=blue,linkcolor=blue,hyperfootnotes=false]{hyperref}
\usepackage{amsmath}
\usepackage{amsthm}
\usepackage{amsfonts}
\usepackage{amssymb}
\usepackage{graphicx}
\usepackage{xcolor}
\usepackage{arydshln}
\usepackage[affil-it]{authblk}
\usepackage{natbib}

\usepackage{xspace}
\usepackage{booktabs}
\usepackage{subcaption}
\usepackage{orcidlink}
\usepackage{afterpage}

\usepackage[textsize=small,textwidth=3.3cm]{todonotes}
\usepackage[linesnumbered,ruled,vlined]{algorithm2e}

\usepackage{tikz}
\usetikzlibrary{datavisualization.formats.functions,shadows}
\usetikzlibrary{decorations.pathreplacing}
\usetikzlibrary{shapes.geometric}
\usetikzlibrary{arrows}
\usetikzlibrary{petri,calc}

\usepackage{cleveref}
\newcommand{\crosspdfcref}[1]{\cref{#1}}
\newcommand{\crosspdfCref}[1]{\Cref{#1}}
\newcommand{\crosspdfref}[1]{\ref{#1}}
\let\crosspdfeqref\eqref
\newtheorem{theorem}{Theorem}[section]

\newtheorem{remark}[theorem]{Remark}
\newtheorem{proposition}[theorem]{Proposition}

\newtheorem{corollary}[theorem]{Corollary}

\Crefformat{appendix}{\S#2#1#3}
\crefname{theorem}{Theorem}{Theorems}
\crefname{example}{Example}{Examples}
\crefname{observation}{Observation}{Observations}
\crefname{remark}{Remark}{Remarks}
\crefname{proposition}{Proposition}{Propositions}
\crefname{lemma}{Lemma}{Lemmas}
\crefname{corollary}{Corollary}{Corollaries}
\crefname{algocf}{Algorithm}{Algorithms}	
\crefname{table}{Table}{Tables}	
\crefname{figure}{Figure}{Figures}
\crefname{algorithm}{Algorithm}{Algorithms}
\crefname{section}{Section}{Sections}
\crefname{algorithm}{Algorithm}{Algorithms}

\makeatletter
\def\blfootnote{\xdef\@thefnmark{}\@footnotetext}
\makeatother

\title{A dive-and-fix approach for large-scale pooling problems\blfootnote{
		\textit{Email addresses:} 
        \texttt{kenixiang@bit.edu.cn} (Ke-Ni Xiang),
		\texttt{weizhiwei@petrochina.com.cn} (Zhi-Wei Wei), 
		\texttt{sunxin6@petrochina.com.cn} (Xin Sun),
		\texttt{wangyanru@bit.edu.cn} (Yan-Ru Wang),
		\texttt{caoyanming@petrochina.com.cn} (Yan-Ming Cao),
		\texttt{chenweikun@bit.edu.cn} (Wei-Kun Chen),
		\texttt{dyh@lsec.cc.ac.cn} (Yu-Hong Dai)
		}
}

\author[a]{Ke-Ni Xiang\,\orcidlink{0009-0007-1268-6483}}
\author[b]{Zhi-Wei Wei\,}
\author[b]{Xin Sun\,}
\author[a]{Yan-Ru Wang\,\orcidlink{0009-0009-6256-2328}}
\author[b]{Yan-Ming Cao\,}
\author[a]{Wei-Kun Chen\,\orcidlink{0000-0003-4147-1346}}
\author[c]{Yu-Hong Dai\,\orcidlink{0000-0002-6932-9512}}

\affil[a]{\small School of Mathematics and Statistics, Beijing Institute of Technology, 100081, Beijing, China}
\affil[b]{\small PetroChina Planning and Engineering Institute and CNPC Laboratory of Oil \& Gas Business Chain Optimization, 100081, Beijing, China}
\affil[c]{\small Academy of Mathematics and Systems Science, Chinese Academy of Sciences, 100081, Beijing, China}

\date{}
\newif\ifarxiv
\arxivtrue %
\usepackage{pdflscape}

\usepackage{etoolbox}
\ifarxiv
\providecommand{\Halmos}{\qedhere}
\providecommand{\AppendixFontSize}{\small}
\DeclareMathOperator{\argmin}{\text{argmin}\xspace}
\usepackage{comment}
\makeatletter
\AddToHook{cmd/appendix/before}{\def\cref@section@alias{appendix}\def\cref@subsection@alias{appendix}}
\makeatother

\newcommand{\LP}{\text{LP}\xspace}
\newcommand{\NLP}{\text{NLP}\xspace}

\newcommand{\TPrestricted}[1]{{\rm ({\color{black}TP(#1)})}\xspace}

\newcommand{\TPaugmentL}[2]{{\rm ({\color{black}$\text{TP}_\text{L}$(#1;\,#2)})}\xspace}

\newcommand{\tblgurobi}{\texttt{GUROBI}\xspace}

\newcommand{\tblmin}{\texttt{AH14}\xspace}
\newcommand{\tbldiving}{\texttt{D\&F}\xspace}
\newcommand{\tbldivingrule}{\texttt{OR}\xspace}
\newcommand{\tbldivingr}{\texttt{ROR}\xspace}
\newcommand{\tbldivingo}{\texttt{OR'}\xspace}
\newcommand{\tbldivingor}{\texttt{ROR'}\xspace}
\newcommand{\tblbeam}{\texttt{D\&F+BS}\xspace}
\newcommand{\tblbasic}{\texttt{D\&F+bBS}\xspace}
\newcommand{\tblgalini}{\texttt{DG15}\xspace}

\newcommand{\tblbound}{\texttt{LB}\xspace}

\newcommand{\tbltime}{\texttt{T}\xspace}
\newcommand{\tblgap}{\texttt{G(\%)}\xspace}

\newcommand{\tblnum}{\texttt{\#}\xspace}

\newcommand{\BnB}{\text{B\&B}\xspace}

\newcommand{\MILP}{{MILP}\xspace}

\newcommand{\solver}[1]{\textsc{#1}\xspace}
\newcommand{\gurobi}{\solver{Gurobi}}

\newcommand{\appref}[1]{Appendix~\crosspdfref{#1}}

\else

\newcommand{\qedhere}{\Halmos}
\fi

\newif\iflastwasMath
\lastwasMathfalse

\usepackage{natbib}
\bibpunct[, ]{(}{)}{,}{a}{}{,}%
\def\BIBand{and}%

\makeatletter
\newcommand{\smartcitet}[1]{%
	\@tempcnta=0\relax %
	\@for\@citea:=#1\do{\advance\@tempcnta by 1\relax}%
	\@tempcntb=0\relax %
	\@for\@citea:=#1\do{%
		\advance\@tempcntb by 1\relax %
		\citet{\@citea}%
		\ifnum\@tempcntb<\@tempcnta %
		\ifnum\@tempcntb=\numexpr\@tempcnta-1\relax %
		\ifnum\@tempcnta>2 %
		,\ \BIBand\ %
		\else
		\ \BIBand\ %
		\fi
		\else
		,\ %
		\fi
		\fi
	}%
}
\makeatother

\newcommand{\keywords}[1]{\textbf{Keywords}: #1}

\begin{document}
	\maketitle

	\begin{abstract}
		The pooling problem is an NP-hard nonconvex bilinear programming problem that has many industrial applications,
		including petrochemical refining,
		wastewater treatment,
		natural gas transportation,
		open-pit mining,
		and animal feed problems.
		In this paper, we develop a dive-and-fix approach
		which starts with the all-zero trivial solution and then
		iteratively augments the current solution by involving a new terminal node until all terminal nodes are considered.
		Two key advantages of the proposed dive-and-fix approach  that make it particularly suitable for solving large-scale pooling problems are as follows.
		First, it only requires solving linear programming  subproblems, each of which considers a single terminal node.
		Second, it is guaranteed to return a feasible solution (usually with high solution quality).
		As a byproduct of our analysis, we prove that checking whether the optimal value of a pooling problem is zero can be accomplished in polynomial time, which closes an open question in the literature.
		Finally, computational results on  $179$ benchmark pooling instances demonstrate the effectiveness and efficiency of the proposed dive-and-fix algorithm over the  direct use of a general-purpose global solver and two state-of-the-art algorithms in the literature.

	\end{abstract}


	\section{Introduction}\label{sec:Intro}

The pooling problem is a classic network flow problem on a directed graph with three layers of nodes: source nodes, pool nodes, and terminal nodes.
This problem involves directing flow from source nodes to terminal nodes, potentially routing it through intermediate pool nodes.
The flow originating from the source nodes is characterized by known attribute qualities. 
At the pool and terminal nodes, incoming flows are blended, with the attribute qualities mixing linearly, that is,
the attribute qualities at any given node are combined in proportion to the incoming flows.
The objective of the pooling problem is to minimize the total weight (or cost) associated with routing these flows while satisfying capacity constraints of the nodes and arcs, as well as the attribute quality requirements at the terminal nodes.
{The problem has a wide variety of applications, including petrochemical refining \citep{Haverly1978,Baker1985}, 
wastewater treatment \citep{Galan1998,Misener2010}, 
natural gas transportation \citep{Romo2009,Rios-Mercado2015}, 
open-pit mining \citep{Blom2014,Boland2017}, 
and animal feed problems \citep{Grothey2023}. }

Due to its wide range of applications, various algorithms have been proposed in the literature.
One primary category of algorithms is based on the branch-and-bound (\BnB) framework. 
These include global algorithms \citep{Tawarmalani2002,Misener2011,Luedtke2020,Ceccon2022,Jalilian2026} based on various bilinear programming formulations \citep{Haverly1978,BenTal1994,Audet2004,Alfaki2013Multi,Alfaki2013,Boland2016,Grothey2023}
that are guaranteed to return an optimal solution,
and discretization methods \citep{Pham2009,Dey2015,Castro2023}, which first construct mixed-integer linear programming (\MILP) restrictions and then solve the resultant problem using off-the-shelf \MILP solvers. 
While \BnB algorithms are effective in finding high-quality feasible or optimal solutions, due to the exponential complexity, they typically exhibit low computational efficiency.

To bypass the difficulty, various local heuristic algorithms have been proposed in the literature, including
successive linear programming type algorithms \citep{Haverly1978,Lasdon1990}, 
variable neighborhood search \citep{Audet2004}, 
greedy construction heuristic \citep{Alfaki2014}, 
and generalized Benders decomposition heuristic search \citep{Floudas1990a}; 
see \citet{Misener2009,Gupte2017} for a comprehensive review of algorithms of solving pooling problems.
Unfortunately, most of these heuristic algorithms do not provide a performance guarantee; in particular, they may even fail to return a feasible solution. 

\subsection{Contributions and Outline}
The motivation of this paper is to propose an algorithm that is guaranteed to find a feasible solution for the pooling problem  (likely with a high solution quality) while maintaining high computational efficiency.
In particular, 
\begin{itemize}
\item We revisit the terminal proportion (TP) formulation of \citet{Alfaki2013,Boland2016} involving the routing and proportion variables, and transform it into a formulation that only involves the routing variables. 
Based on the new formulation, we investigate a class of restriction problems in which only a subset of terminal nodes is  considered and discuss how to augment an existing feasible solution, by incorporating a new terminal node, to obtain a better feasible solution for the pooling problem.  
The latter can be achieved by solving an augmentation linear programming (\LP) subproblem. 
As a byproduct of our analysis, we prove that checking whether the optimal value of a pooling problem is zero can be accomplished in polynomial time, which closes the open question posed by \cite{Gupte2017}.
\item 
Based on the LP augmentation subproblems, we {first} develop a greedy based dive-and-fix heuristic algorithm that starts with the all-zero trivial solution and  then
iteratively augments the current solution by adding a new terminal node that provides the greatest objective improvement (among all unconsidered terminal nodes) until all terminal nodes are considered. 
To improve the solution quality, we incorporate the beam-search strategy \citep{Russell2010} into the dive-and-fix framework, leading to a beam-search enhanced dive-and-fix algorithm.
{Whereas} the {greedy based} dive-and-fix algorithm {retains only the most promising augmented solution at each iteration}, the {beam-search enhanced variant retains multiple promising augmented solutions according to their potential future effect}, thereby enhancing its ability to {find high-quality solutions}.
\end{itemize}
Through extensive computational experiments on $179$ benchmark pooling instances, we demonstrate the effectiveness and efficiency of  the proposed dive-and-fix algorithms over the direct use of the general-purpose global solver Gurobi and the two state-of-the-art algorithms of \citet{Dey2015} and \citet{Alfaki2014}.

An extended abstract of this paper can be found in \cite{Xiang2026}.
Compared with the conference version,
this paper develops beam-search enabled dive-and-fix algorithm to enhance the capability of the proposed dive-and-fix algorithm in finding a high-quality solution.
% and provides a theoretical analysis of the complexity of the proposed algorithms.
Moreover, extensive computational results are also reported in this paper.

The rest of the paper is organized as follows.
\cref{sect:problem-description} introduces the problem formulations.
\cref{sect:diving-description} studies the restriction and augmentation problems for the pooling problem. 
\cref{sect:heuristic} develops the dive-and-fix heuristic algorithms.
\cref{sect:numerical-result} reports the computational results.
Finally, \cref{subsec:conclusion} concludes the paper.
	\section{Problem formulations}\label{sect:problem-description}

Consider a directed graph $G = (N, A)$, where 
$N$ and $A$ are the sets of nodes and arcs, respectively. 
The nodes in $N$ are categorized into three mutually exclusive types: source nodes in $S$, pool nodes in $P$, and terminal nodes in $T$. 
The set of arcs $A$ is a subset of $(S \times P) \cup (S \times T) \cup (P \times P) \cup (P \times T)$. 
In this paper, we address the generalized pooling problem (GPP) {\citep{Audet2004,Meyer2006}}, which, compared with the standard pooling problem (SPP), allows for arcs between pool nodes. 

Each node $j \in N$ is assigned a capacity $u_j$. 
In particular, $u_s$ denotes the total supply of raw materials at source $s \in S$, $u_p$ stands for the processing capacity at pool $p \in P$, and $u_t$ indicates the maximum demand for products at terminal $t \in T$. 
For each arc $(i, j) \in A$, $u_{ij}$ specifies the upper bound for the amount of flow along the arc, while $c_{ij}$ indicates the weight (or cost) of a unit flow sent from node $i$ to node $j$.

Let $K$ be the set of attributes. 
The quality of attribute $k \in K$ at source $s \in S$ is denoted as $\lambda_{sk}$. 
In this work, we assume that the flow is blended linearly \citep{Gupte2017}, that is, the quality of attribute $k \in K$ at a node $j \in P \cup T$ is a weighted average of those of the incoming flows.
At each terminal $t \in T$, the flow has minimum and maximum quality thresholds  for each attribute $k \in K$, denoted by $\lambda_{tk}^{\min}$ and $\lambda_{tk}^{\max}$.
{A summary of the notation is provided in \crosspdfcref{tab:notation-tp} of \appref{appendix-notation}.}

The pooling problem aims to determine a flow routing that minimizes the total weight {(or cost)}, 
subject to the capacity constraints on nodes and arcs and the attribute quality constraints at the terminals.
Various mathematical formulations for the pooling problem have been proposed in the literature; see \cite{Haverly1978,BenTal1994,Tawarmalani2002,Audet2004,Alfaki2013Multi,Alfaki2013,Boland2016,Grothey2023}.
In the following, we will focus on the TP formulation \citep{Alfaki2013,Boland2016}, as it is highly relevant to our work. 

\subsection{Terminal proportion formulation for the pooling problem}\label{subsec:problem-definition-TP}

Let $N_j^- := \{i \in N : (i,j ) \in A \}$ and $N_j^+ := \{ i \in N: (j, i) \in A \}$ denote the sets of in-neighbors and out-neighbors of node $j \in N$, respectively,
$T_{p} \subseteq T$ be the subset of terminals reachable from a pool $p \in P$, and 
$S_t \subseteq S$ and $P_t \subseteq P$ be the sets of sources and pools that have a path to terminal $t$.
We use variable $y_{ij}$ to denote the flow on arc $(i,j) \in A$,  
variable $x_{ip}^t$ to represent the flow on arc $(i, p) \in A$ (where $p \in P$ and $i \in N^-_p$) that is destined to terminal $t \in T_p$, 
and variable $q_p^t$ to denote the proportion of the total flow at pool $p \in P$ that is destined to terminal $t\in T_p$. 
Then, the TP formulation \citep{Alfaki2013,Boland2016} for the pooling problem can be written as:
\begin{align}
	\tag{TP}
	\label{prob:pooling-TP0}
	 \min_{x,\,y, \,q}\ \left\{ \sum_{t \in T} \left(\sum_{p \in P_t} \sum_{i \in N_p^-} c_{ip} x^t_{ip}  + \sum_{i \in N^-_t} c_{it} y_{it} \right) : \eqref{cons:tp-source-pool-capacity} \text{--} \eqref{cons:tp-range-q} \right\}, 
\end{align}
where 
\begin{subequations}\label{prob:pooling-TP-cons}
	\begin{align}
		& \sum_{t \in T} \left(\sum_{p \in   P_t\cap N_i^+} x^t_{ip}\right) + \sum_{t \in N^+_i\cap T} y_{it}\le u_i, \ \forall \ i \in S\cup P, \label{cons:tp-source-pool-capacity}\\
		& \sum_{i \in N_{t}^-} y_{it} \le u_t, \ \forall \ t \in T, \label{cons:tp-terminal-capacity}\\
		& {\sum_{t \in T_p}x_{ip}^t \le u_{ip}, \ \forall~p\in P, ~i \in N_p^-}, \label{cons:tp-arc-x-capacity}\\
		& y_{it} \le u_{it},~\forall~t \in T,~i \in N_t^-, \label{cons:tp-arc-y-capacity}\\
		& \sum_{i \in N_p^-}x_{ip}^t =\sum_{p' \in  P_t\cap N_p^+}x_{pp'}^t+ \chi_{pt} y_{pt},~\forall~t \in T,~p\in P_t, \label{cons:tp-flow-equation}\\
		& \lambda_{tk}^{\min} \sum_{i \in N_t^-} y_{it}\leq \sum_{s \in S_t} \sum_{p \in P_t\cap N_s^+} \lambda_{sk} x_{sp}^t + \sum_{s \in S_t\cap N_t^-}  \lambda_{sk} y_{st}\leq \lambda^{\max}_{tk} \sum_{i \in N_t^-} y_{it}, \ \forall \ t \in T, \ k \in K, \label{cons:tp-terminal-attributes-max}\\
		& x_{ip}^t = q_{p}^t y_{ip},~\forall~t \in T,~p \in P_t, ~i \in N^-_{p}, \label{cons:tp-x-y-q-relation}\\
		& \sum_{t \in T_p} q_p^t = 1, ~\forall~p \in P, \label{cons:tp-q-sum} \\
		& x_{ip}^t \in \mathbb{R}_+, \ \forall \ t \in T, \ p \in P_t, \ i \in N^-_p, \label{cons:tp-range-x}\\
		& y_{ij} \in \mathbb{R}_+, \ \forall \ j \in P \cup T, \ i \in N^-_j, \label{cons:tp-range-y}\\
		& q_p^t \in [0,1] , \ \forall \ t \in T, \ p \in P_t. \label{cons:tp-range-q}
	\end{align}
\end{subequations}
The objective is to minimize the total weight associated with routing the flows.
Constraints \eqref{cons:tp-source-pool-capacity}--\eqref{cons:tp-arc-y-capacity} enforce the capacity restrictions on the nodes and arcs. 
Constraints \eqref{cons:tp-flow-equation} ensure the flow conservation at each pool $p$, where $\chi_{pt}=1$ if $(p,t)\in A$ and $\chi_{pt}=0$ otherwise.
Constraints \eqref{cons:tp-terminal-attributes-max} require the quality attributes at each terminal to be within the required thresholds.
Constraints \eqref{cons:tp-x-y-q-relation} ensure that the flow on arc $(i,p)$ times the proportion of the flow at pool $p$ destined to terminal $t$ is equal to the flow on arc $(i, p) \in A$ destined to terminal $t \in T_p$, and
constraints \eqref{cons:tp-q-sum} enforce that at each pool, the sum of the proportions of the flow destined to the terminals must be equal to one.

\subsection{Projecting the proportion variables out from the formulation}
Problem \eqref{prob:pooling-TP0} is a nonconvex nonlinear  programming (\NLP) problem  that involves routing variables $x$ and $y$ and proportion variables $q$.
The following proposition shows that  proportion variables $q$ can be equivalently projected out from formulation \eqref{prob:pooling-TP0}.

\begin{proposition}\label[proposition]{keypro}
	If $(x,y,q)$ satisfies the system \eqref{cons:tp-x-y-q-relation}--\eqref{cons:tp-range-q}, then $(x,y)$ satisfies the system \eqref{cons:tp-range-x}--\eqref{cons:tp-range-y} and
	\begin{align}
		& x_{i_1p}^t y_{i_2p} = x_{i_2p}^t y_{i_1p},~\forall~t \in T,~p \in P_t, ~i_1,i_2 \in N^-_{p}~\text{with}~i_1 \neq i_2, \label{cons:xy1}\\
		& y_{ip} = \sum_{t \in T_p} x_{ip}^t,~\forall~p \in P,~i \in N_p^-.\label{cons:xy2}
	\end{align}
	Conversely, if $(x,y)$ satisfies the system \eqref{cons:tp-range-x}--\eqref{cons:tp-range-y} and \eqref{cons:xy1}--\eqref{cons:xy2}, then there exists a vector $q$ for which the system \eqref{cons:tp-x-y-q-relation}--\eqref{cons:tp-range-q} holds at $(x,y,q)$.
\end{proposition}
\begin{proof}
	Suppose that $(x,y,q)$ satisfies the system \eqref{cons:tp-x-y-q-relation}--\eqref{cons:tp-range-q}.
	From \eqref{cons:tp-x-y-q-relation}, we have $x_{i_1p}^t y_{i_2p} = q_p^t y_{i_1p} y_{i_2p}= x_{i_2p}^t y_{i_1p}$; therefore \eqref{cons:xy1} holds at $(x,y)$. 
	Summing \eqref{cons:tp-x-y-q-relation} over $t \in T_p$ and using \eqref{cons:tp-q-sum} yields $\sum_{t \in T_p}x_{ip}^t = \sum_{t \in T_p} q_p^t y_{ip}= y_{ip}$, and therefore \eqref{cons:xy2} also holds at $(x,y)$. 
	Conversely, suppose that $(x,y)$ satisfies the system \eqref{cons:tp-range-x}--\eqref{cons:tp-range-y} and \eqref{cons:xy1}--\eqref{cons:xy2}.
	Let ${q}$ be defined as follows:
	\begin{equation*}
		\begin{aligned}
			& {q}_{p}^t = 
			\left\{
			\begin{aligned}
				&  {x_{i_0p}^t}/{y_{i_0p}},
				&&  \text{if} ~
				 {y}_{i_0p} >0~\text{for some}~i_0 \in N_p^-; \\
				&  {1}/{|T_p|} , 
				&& \text{otherwise},
			\end{aligned}
			\right.
			\ \forall~t \in T,~p \in P_t.
		\end{aligned}
	\end{equation*}
	By direct verification, \eqref{cons:tp-x-y-q-relation}--\eqref{cons:tp-range-q} hold at $(x,y,q)$.
	\Halmos
\end{proof}

\cref{keypro} implies that we can replace \eqref{cons:tp-x-y-q-relation}--\eqref{cons:tp-q-sum} and  \eqref{cons:tp-range-q} by \eqref{cons:xy1}--\eqref{cons:xy2} in formulation \eqref{prob:pooling-TP0}, obtaining an equivalent formulation:
\begin{align}\label{prob:pooling-TP}
	\tag{TP'}
	\min_{x,\,y}\ \left\{ \sum_{t \in T} \left(\sum_{p \in P_t} \sum_{i \in N_p^-} c_{ip} x^t_{ip}  + \sum_{i \in N^-_t} c_{it} y_{it} \right)  : \eqref{cons:tp-source-pool-capacity}\text{--} \eqref{cons:tp-terminal-attributes-max},~\eqref{cons:tp-range-x}\text{--}\eqref{cons:tp-range-y},~\eqref{cons:xy1}\text{--}\eqref{cons:xy2} \right\}, 
\end{align}
which involves only the $(x,y)$ variables.
This transformation plays a crucial role in the algorithmic design of the coming dive-and-fix approach; see \cref{sect:diving-description,sect:heuristic}.

	\section{Restriction and augmentation problems for the pooling problem}
\label{sect:diving-description}

In this section, we first consider restriction problems of \eqref{prob:pooling-TP}  where only a subset of the terminals is considered and analyze their relation to the original  problem \eqref{prob:pooling-TP}.
Then, we show how to augment an existing feasible solution, for which only a subset of terminals is considered, by additionally considering another terminal.
We analyze the relationships among the different augmentation problems, which, as a byproduct of analysis, closes the open question of \cite{Gupte2017}. 

\subsection{Restriction problem}
\label{subsect:restricted}

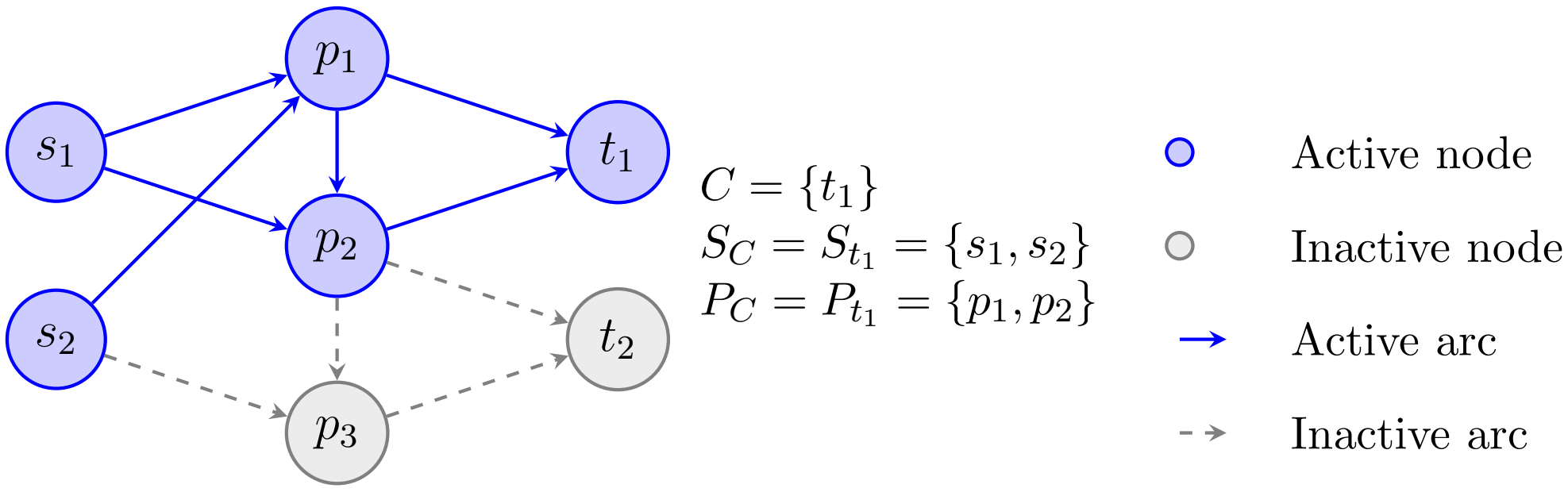
\begin{figure}[H]
	\centering
	\begin{tikzpicture}[>=stealth, scale=.78]
    \begin{scope}
        \tikzstyle{activenode}=[thick,draw=blue,fill=blue!20,circle,minimum size=22]
        \tikzstyle{inactivenode}=[thick,draw=gray,fill=gray!15,circle,minimum size=22]
        \node (InputOne) [activenode] at (0,1) {$s_1$};
        \node (InputTwo) [activenode] at (0,-1) {$s_2$};
        \node (PoolOne) [activenode] at (3,2) {$p_1$};
        \node (PoolTwo) [activenode] at (3,0) {$p_2$};
        \node (PoolThree) [inactivenode] at (3,-2) {$p_3$};
        \node (OutputOne) [activenode] at (6,1) {$t_1$};
        \node (OutputTwo) [inactivenode] at (6,-1) {$t_2$};
        \draw[->, thick, blue] (InputOne) -- (PoolOne);
        \draw[->, thick, blue] (InputTwo) -- (PoolOne);
        \draw[->, thick, blue] (InputOne) -- (PoolTwo);
        \draw[->, thick, blue] (PoolOne) -- (OutputOne);
        \draw[->, thick, blue] (PoolTwo) -- (OutputOne);
        \draw[->, thick, blue] (PoolOne) -- (PoolTwo);
        \draw[->, thick, gray, dashed] (InputTwo) -- (PoolThree);
        \draw[->, thick, gray, dashed] (PoolTwo) -- (OutputTwo);
        \draw[->, thick, gray, dashed] (PoolThree) -- (OutputTwo);
        \draw[->, thick, gray, dashed] (PoolTwo) -- (PoolThree);
    \end{scope}

    \begin{scope}[shift={(12, 1)}]
        \filldraw[fill=blue!20, draw=blue, thick] (0,0) circle (4pt);
        \node at (1,0) [font=\small, anchor=west] {Active node};
        \filldraw[fill=gray!15, draw=gray, thick] (0,-1) circle (4pt);
        \node at (1,-1) [font=\small, anchor=west] {Inactive node};
        \draw[->, thick, blue] (0,-2) -- (0.5,-2);
        \node at (1,-2) [font=\small, anchor=west] {Active arc};
        \draw[->, thick, gray, dashed] (0,-3) -- (0.5,-3);
        \node at (1,-3) [font=\small, anchor=west] {Inactive arc};
    \end{scope}

    \begin{scope}[xshift=9cm, yshift=0cm]
        \node (def) at (0,0) [align=left, font=\small] {
            $C = \{t_1\}$\\
            $S_C = S_{t_1} = \{s_1, s_2\}$\\
            $P_C = P_{t_1} = \{p_1, p_2\}$
        };
    \end{scope}
\end{tikzpicture}
	\caption{Illustration of the restriction problem with $C=\{t_1\}$.}
	\label{fig:restriction-example}
\end{figure}

In this section, we consider a restriction of problem \eqref{prob:pooling-TP}, where only a subset $C\subseteq T$ of terminals is considered while the remaining terminals are deactivated (i.e., the demands of such terminals are set to $0$).
Such a restriction is also a pooling problem but with a much smaller underlying graph.
Indeed, for a source or pool node, if there does not exist a path from it to any terminal in set $C$, 
then in an optimal solution of the restriction problem, the incoming or outgoing flow associated with the node must be $0$.
This means that the node and its incident arcs are irrelevant and can be removed in the  restriction problem. 
Letting $S_C := \cup_{t \in C} S_t$ and  $P_C := \cup_{t \in C} P_t$ denote the subsets of sources and pools, respectively, that have a path to at least one terminal in $C$. 
Then for the restriction problem, only the nodes in $S_C\cup P_C \cup C$ and the arcs between these nodes (in the original graph) need to be considered.
An illustrative example of the nodes and arcs in the underlying graph of the restriction problem is presented in 
\Cref{fig:restriction-example}.

{We now present the problem formulation for the restriction problem associated with the terminal set $C$.}
Letting
$x^C := \{x_{ip}^t\}_{t \in C, \, p \in P_t, \, i \in N^-_p}$ and
$y^C := \{y_{ij}\}_{j \in P_C \cup C, \,  i \in N^-_j}$
denote the routing variables associated with terminals in $C$,
then the restriction of problem \eqref{prob:pooling-TP} can be presented as

\begin{align}\label{prob:pooling-TP-restricted}
	\tag{TP($C$)}
	\min_{x^C,\,y^C}\ \left\{ \sum_{t \in C} \left(\sum_{p \in P_t} \sum_{i \in N_p^-} c_{ip} x^t_{ip}  + \sum_{i \in N^-_t} c_{it} y_{it} \right) : \eqref{cons:tp-re-source-pool-capacity}\text{--} \eqref{cons:tp-re-range-y} \right\}, 
\end{align}
where 
\begin{subequations}\label{prob:pooling-TP-restricted-cons}
	\begin{align}
		& \sum_{t \in C} \left(\sum_{p \in  P_t\cap N_i^+} x^t_{ip}\right) + \sum_{t \in N^+_i\cap C} y_{it}\le u_i, \ \forall \ i \in S_C\cup P_C, \label{cons:tp-re-source-pool-capacity}\\
		& \sum_{i \in N_{t}^-} y_{it} \le u_t, \ \forall \ t \in C, \label{cons:tp-re-terminal-capacity}\\
		& \sum_{t \in T_p\cap C}x_{ip}^t \le u_{ip}, \ \forall~p\in P_C, ~i \in N_p^-, \label{cons:tp-re-arc-capacity-x}\\
		& y_{it}\leq u_{it},~\forall~t \in C,~i \in N_t^-, \label{cons:tp-re-arc-capacity-y}\\
		& \sum_{i \in N_p^-}x_{ip}^t =\sum_{p' \in P_t\cap N_p^+}x_{pp'}^t+ \chi_{pt} y_{pt},~\forall~t \in C,~p\in P_t, \label{cons:tp-re-flow-equation}\\
		& \lambda_{tk}^{\min} \sum_{i \in N_t^-} y_{it} \le \sum_{s \in S_t} \sum_{p \in P_t\cap N_s^+} \lambda_{sk} x_{sp}^t + \sum_{s \in S_t\cap N_t^-}  \lambda_{sk} y_{st}\leq \lambda^{\max}_{tk} \sum_{i \in N_t^-} y_{it}, \ \forall \ t \in C, \ k \in K, \label{cons:tp-re-terminal-attributes-max}\\
		& x_{i_1p}^t y_{i_2p} = x_{i_2p}^t y_{i_1p},~\forall~t \in C,~p \in P_t, ~i_1, i_2 \in N^-_{p}~\text{with}~i_1 \neq i_2, \label{cons:tp-re-xy1}\\
		& y_{ip} = \sum_{t \in T_p \cap C} x_{ip}^t,~\forall~p \in P_C,~i \in N_p^-, \label{cons:tp-re-xy2}\\
		& x_{ip}^t \in \mathbb{R}_+, \ \forall \ t \in C, \ p \in P_t, \ i \in N^-_p, \label{cons:tp-re-range-x} \\
		& y_{ij} \in \mathbb{R}_+, \ \forall \ j \in P_C \cup C, \  i \in N^-_j. \label{cons:tp-re-range-y}%
	\end{align}
\end{subequations}

Mathematically, problem \eqref{prob:pooling-TP-restricted} can be obtained by setting
\begin{equation}
	\begin{aligned}
		& y_{ij} = 0 ,\ \forall~ j \in (P \cup T) \backslash (P_C\cup C) ,\ i \in N^-_j , ~~ x_{ip}^t = 0 ,\ \forall ~t \in T \backslash C ,\ p \in P_t ,\ i \in N^-_p,  
	\end{aligned}
\end{equation}
and removing the redundant constraints from \eqref{prob:pooling-TP}.
As such, solving \eqref{prob:pooling-TP-restricted} yields a feasible solution of problem \eqref{prob:pooling-TP}.
Note that, compared with the original problem \eqref{prob:pooling-TP}, problem \eqref{prob:pooling-TP-restricted}  has fewer variables and constraints, and particularly, fewer bilinear terms, which makes it much easier to be solved.  
To further illustrate this, let us consider the special case in which $C = \{\tau\}$ contains a single terminal. 
In this case, constraints \eqref{cons:tp-re-xy2} reduce to $y_{ip}=x_{ip}^\tau$ for $ p \in P_{\tau}$ and $i \in N_p^-$
and constraints \eqref{cons:tp-re-xy1} become redundant.
Therefore, 
problem \eqref{prob:pooling-TP-restricted} reduces to an \LP problem (that can usually be solved efficiently using state-of-the-art \LP solvers).
\begin{remark}\label[remark]{corollary:tp-tau}
	Letting $\tau \in T$, and $o^*$ and $o^{\tau}$ be the optimal values of problems \eqref{prob:pooling-TP} and 
	\TPrestricted{$\{\tau\}$}, respectively,
	it then follows $o^* \leq o^\tau\leq 0$. 
\end{remark}

For any $C$, we can recover a feasible solution for \eqref{prob:pooling-TP} from a feasible solution  of problem  \eqref{prob:pooling-TP-restricted}.
The following proposition shows that
we can derive a feasible solution to \eqref{prob:pooling-TP-restricted}
from a feasible solution of the problem \eqref{prob:pooling-TP} as well.

\begin{proposition}\label[proposition]{lemma2}
	Letting $(\hat{x}, \hat{y})$ be a feasible solution of \eqref{prob:pooling-TP} and
	 $(\bar{x}^{C}, \bar{y}^{C})$ be defined by
	\begin{equation}\label{tmpeq}
		\begin{aligned}
		& \bar{x}_{ip}^t =  \hat{x}_{ip}^t, \ \forall \ t \in C, \ p \in P_t, \ i \in N^-_p, \\  
		& \bar{y}_{ip}=  \sum_{t \in T_p \cap C} \hat{x}_{ip}^t,~\forall~ p \in P_C, ~i \in N_{p}^-, \quad
		\bar{y}_{it}=\hat{y}_{it},~\forall~t \in C,~i \in N_{t}^-,
		\end{aligned}
	\end{equation}
	where $C \subseteq T$.
	Then $(\bar{x}^{C}, \bar{y}^{C})$ is a feasible solution of problem \eqref{prob:pooling-TP-restricted}.
\end{proposition}
\begin{proof}
	It suffices to prove that \eqref{cons:tp-re-xy1} holds at $(\bar{x}^{C}, \bar{y}^{C})$.
	By \cref{keypro}, there exists a vector $ \hat{q}$ for which $(\hat{x}, \hat{y}, \hat{q})$ is a feasible solution for problem \eqref{prob:pooling-TP0}. 
	Letting $t \in C$,  $p \in P_t$, and $i_1,i_2 \in N^-_{p}$ with $i_1 \neq i_2$,
	then 	for each $t' \in T_p \cap C$, it follows that
	\begin{align}\label{cons:cross-x-x-xbar-0}
		\bar{x}_{i_1p}^t \bar{x}^{t'}_{i_2p} 
		\overset{\text{(a)}}{=} 
		(\hat{q}_p^t \hat{y}_{i_1p}) (\hat{q}_p^{{t'}} \hat{y}_{i_2 p}) = (\hat{q}_p^{{t'}} \hat{y}_{i_1p}) (\hat{q}_p^{t} \hat{y}_{i_2 p}) 
		\overset{\text{(b)}}{=} 
		\bar{x}_{i_1p}^{{t'}} \bar{x}^t_{i_2p}, 
	\end{align}
	where (a) and (b) follow from the first equation in \eqref{tmpeq} and \eqref{cons:tp-x-y-q-relation} (as $(\hat{x}, \hat{y}, \hat{q})$ is feasible for \eqref{prob:pooling-TP0}).
	Summing constraints \eqref{cons:cross-x-x-xbar-0} over $t' \in T_p \cap C$ and using the second equation in \eqref{tmpeq}, we obtain 
	$\bar{x}_{i_1 p}^t \bar{y}_{i_2p} = \bar{x}_{i_2 p}^t \bar{y}_{i_1 p}$, which completes the proof. 
	\Halmos
\end{proof}

\subsection{Augmentation problem}
\label{subsect:augmenting}

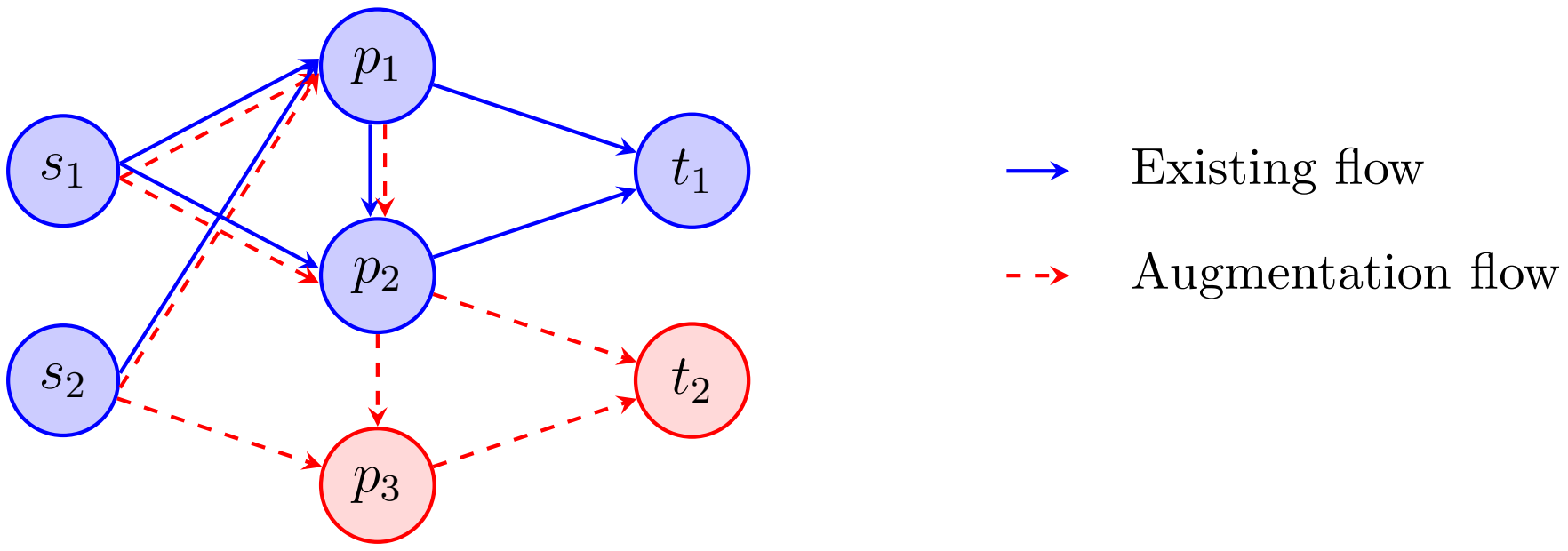
\begin{figure}[H]
	\centering
	\begin{tikzpicture}[>=stealth, scale=.78]
    \tikzstyle{fixednode}=[thick,draw=blue,fill=blue!20,circle,minimum size=22]
    \tikzstyle{newnode}=[thick,draw=red,fill=red!15,circle,minimum size=22]

    \node (InputOne) [fixednode] at (0,1) {$s_1$};
    \node (InputTwo) [fixednode] at (0,-1) {$s_2$};
    \node (PoolOne) [fixednode] at (3,2) {$p_1$};
    \node (PoolTwo) [fixednode] at (3,0) {$p_2$};
    \node (PoolThree) [newnode] at (3,-2) {$p_3$};
    \node (OutputOne) [fixednode] at (6,1) {$t_1$};
    \node (OutputTwo) [newnode] at (6,-1) {$t_2$};

    \draw[->, thick, blue] ([yshift=2pt]InputOne.east) -- ([yshift=2pt]PoolOne.west);
    \draw[->, thick, red, dashed] ([yshift=-2pt]InputOne.east) -- ([yshift=-2pt]PoolOne.west);
    \draw[->, thick, blue] ([yshift=2pt]InputTwo.east) -- ([yshift=2pt]PoolOne.west);
    \draw[->, thick, red, dashed] ([yshift=-2pt]InputTwo.east) -- ([yshift=-2pt]PoolOne.west);
    \draw[->, thick, blue] ([yshift=2pt]InputOne.east) -- ([yshift=2pt]PoolTwo.west);
    \draw[->, thick, red, dashed] ([yshift=-2pt]InputOne.east) -- ([yshift=-2pt]PoolTwo.west);
    \draw[->, thick, blue] ([xshift=-2pt]PoolOne.south) -- ([xshift=-2pt]PoolTwo.north);
    \draw[->, thick, red, dashed] ([xshift=2pt]PoolOne.south) -- ([xshift=2pt]PoolTwo.north);

    \draw[->, thick, blue] (PoolOne) -- (OutputOne);
    \draw[->, thick, blue] (PoolTwo) -- (OutputOne);

    \draw[->, thick, red, dashed] (InputTwo) -- (PoolThree);
    \draw[->, thick, red, dashed] (PoolTwo) -- (OutputTwo);
    \draw[->, thick, red, dashed] (PoolThree) -- (OutputTwo);
    \draw[->, thick, red, dashed] (PoolTwo) -- (PoolThree);

    \begin{scope}[shift={(9, 1)}]

        \draw[->, thick, blue] (0,0) -- (0.6,0);
        \node at (1,0) [font=\small, anchor=west] {Existing flow};

        \draw[->, thick, red, dashed] (0,-1) -- (0.6,-1);
        \node at (1,-1) [font=\small, anchor=west] {Augmentation flow};
    \end{scope}
\end{tikzpicture}
	\caption{Illustration of the augmentation problem with $C=\{t_1\}$ and $\tau = t_2$.}
	\label{fig:augmentation-example}
\end{figure}

	In this subsection, we consider how to augment a feasible solution of the restriction  problem \eqref{prob:pooling-TP-restricted} to obtain a feasible solution with a better objective value for problem \eqref{prob:pooling-TP}. 
	Suppose that we have a feasible solution $(\bar{x}^C, \bar{y}^C)$ for the restriction problem \eqref{prob:pooling-TP-restricted} (not necessarily optimal), which
	induces a flow allocation from the source nodes to the terminals in $C\subseteq T$. 
	Our motivation is to augment the flow with a new terminal $\tau \in T \backslash C$ without changing the existing flow allocation {associated with} the terminals in $C$,
	such that {the} augmented flow {defines} a feasible solution of \TPrestricted{$C \cup \{\tau\}$} with a better objective value, {thereby yielding} an improved feasible solution of problem \eqref{prob:pooling-TP}.
	\Cref{fig:augmentation-example} illustrates how to augment an existing flow with a new terminal.

{Next, we present the problem formulation for the above augmentation problem.}
In particular, the problem formulation for the augmentation problem can be obtained  by  fixing
\begin{equation}\label{tmp}
	\begin{aligned}
		&  x^{t}_{ip} = \bar{x}^{t}_{ip},~\forall~t \in C,~p \in P_t,~i \in N_p^-, \quad y_{ij} = \bar{y}_{ij}, \ \forall \ j \in (C\cup P_C) \backslash P_{\tau}, \ i \in N_j^-, %
	\end{aligned}
\end{equation}
in problem \TPrestricted{$C \cup \{\tau\}$}.
By removing the fixed variables and redundant constraints from problem \TPrestricted{$C \cup \{\tau\}$} with \eqref{tmp}, we obtain an equivalent augmentation problem defined as follows:
\begin{align}\label{prob:pooling-TP-augmenting}\tag{TP$(C; \tau)$}
		 \min_{x^\tau,\,y^\tau}\ \left\{ \sum_{p \in P_\tau} \sum_{i \in N_p^-} c_{ip} x^\tau_{ip}  + \sum_{i \in N^-_\tau} c_{i\tau} y_{i\tau} : 
		\eqref{cons:tp-au-source-pool-capacity}\text{--} \eqref{cons:tp-au-range-y} \right\}, 
\end{align}
where 
\begin{subequations}\label{prob:pooling-TP-augmenting-cons}
	\begin{align}
		& \sum_{t \in {C}} \left(\sum_{p \in  P_t\cap N_i^+} \bar{x}^t_{ip}\right) + \sum_{t \in N^+_i\cap {C}} \bar{y}_{it} + \sum_{p \in  P_\tau\cap N_i^+} x^\tau_{ip} + \chi_{i\tau} y_{i\tau} \le u_i, \ \forall~ i \in {S_\tau\cup P_\tau}, \label{cons:tp-au-source-pool-capacity}\\
		& \sum_{i \in N_{\tau}^-} y_{i\tau} \le u_\tau, \label{cons:tp-au-terminal-capacity}\\
		& \sum_{t \in {T_p\cap C}}\bar{x}_{ip}^t + x_{ip}^\tau \le u_{ip}, \ \forall~p\in {P_\tau}, ~i \in N_p^-, \label{cons:tp-au-arc-capacity-x}\\
		& y_{i\tau}\leq u_{i\tau},~\forall~i \in N_\tau^-, \label{cons:tp-au-arc-capacity-y}\\
		& \sum_{i \in N_p^-}x_{ip}^\tau =\sum_{p' \in P_\tau\cap N_p^+}x_{pp'}^\tau+ \chi_{p\tau} y_{p\tau},~\forall~p\in P_\tau, \label{cons:tp-au-flow-equation}\\
		& \lambda_{\tau k}^{\min} \sum_{i \in N_\tau^-} y_{i\tau} \leq \sum_{s \in S_\tau} \sum_{p \in P_\tau\cap N_s^+} \lambda_{sk} x_{sp}^\tau + \sum_{s \in S_\tau\cap N_\tau^-}  \lambda_{sk} y_{s\tau}\leq \lambda^{\max}_{\tau k} \sum_{i \in N_\tau^-} y_{i\tau}, \ \forall \ k \in K, \label{cons:tp-au-terminal-attributes-max} \\
		& \bar{x}_{i_1p}^t y_{i_2p} = \bar{x}_{i_2p}^t y_{i_1p},~\forall~t \in C,~p \in P_t \cap P_\tau, ~i_1,i_2 \in N^-_{p}~\text{with}~i_1 \neq i_2, \label{cons:tp-au-xy1}\\
		& x_{i_1p}^\tau y_{i_2p} = x_{i_2p}^\tau y_{i_1p},~\forall~p \in P_\tau, ~i_1,i_2 \in N^-_{p}~\text{with}~i_1 \neq i_2, \label{cons:tp-au-xy1-tau}\\
		& y_{ip} = \sum_{t \in T_p \cap C} \bar{x}_{ip}^t + x_{ip}^\tau,~\forall~p \in P_\tau,~i \in N_p^-, \label{cons:tp-au-xy2}\\
		& x_{ip}^\tau \in \mathbb{R}_+, \ \forall \ p \in P_\tau, \ i \in N^-_p, \label{cons:tp-au-range-x}\\
		& y_{ij} \in \mathbb{R}_+, \ \forall \ j \in P_\tau \cup \{\tau\}, \  i \in N^-_j. \label{cons:tp-au-range-y} %
	\end{align}
\end{subequations}
Note that problem \eqref{prob:pooling-TP-augmenting} depends on the solution $(\bar{x}^C, \bar{y}^C)$  but we omit this dependence for notational convenience.
Letting $(\hat{x}^\tau,\hat{y}^\tau)$ be {an} optimal solution of \eqref{prob:pooling-TP-augmenting}, we then {construct} a feasible solution $(\tilde{x}^{C\cup \{\tau\}},\tilde{y}^{C\cup \{\tau\}})$ of problem \TPrestricted{$C\cup\{\tau\}$} as follows:
\begin{equation}
	\label{tmpeq-better-solution}
	\begin{aligned}
		& 
		\tilde{x}_{ip}^t = \bar{x}_{ip}^t, \ \forall \ t \in C, \ p \in P_t, \ i \in N^-_p,\quad
		\tilde{x}_{ip}^{\tau} = \hat{x}_{ip}^{\tau}, \ \forall \ p \in P_{\tau}, \ i \in N^-_p,~ \\
		& 
		\tilde{y}_{ip}=  \sum_{t \in T_p \cap (C \cup \{\tau\})} \tilde{x}_{ip}^t ,~\forall~ p \in P_{C \cup \{\tau\}}, ~i \in N_{p}^-,~\quad
		\tilde{y}_{it}=\bar{y}_{it},~\forall~t \in C,~i \in N_{t}^-, \\
		&
		\tilde{y}_{i\tau}=\hat{y}_{i\tau},~\forall~i \in N_{\tau}^-.
	\end{aligned}
\end{equation}
The resulting solution {has} a better objective value {than that of $(\bar{x}^C,\bar{y}^C)$}.

\subsubsection{Transforming the augmentation problem into an \LP problem}
In general, due to the nonlinear constraints \eqref{cons:tp-au-xy1-tau}, problem \eqref{prob:pooling-TP-augmenting} is an \NLP problem.
In the following, we will equivalently transform it into an \LP problem.
To proceed, observe that as $(\bar{x}^C, \bar{y}^C)$ is a feasible solution of  \eqref{prob:pooling-TP-restricted}, \eqref{cons:tp-re-xy1} and \eqref{cons:tp-re-xy2} must hold at $(\bar{x}^C, \bar{y}^C)$. 
{Substituting \eqref{cons:tp-re-xy2} into \eqref{cons:tp-re-xy1}} and evaluating it at $(\bar{x}^C, \bar{y}^C)$, we obtain $\bar{x}_{i_1p}^t \sum_{t' \in T_p \cap C} \bar{x}_{i_2p}^{t'} = \bar{x}_{i_2p}^t \sum_{t' \in T_p \cap C} \bar{x}_{i_1p}^{t'}$. 
This, together with \eqref{cons:tp-au-xy2}, implies that \eqref{cons:tp-au-xy1}  can be equivalently presented as follows:	
\begin{align}\label{cons:tp-au-xy3}
	& \bar{x}_{i_1p}^t x^\tau_{i_2p} = \bar{x}_{i_2p}^t x^\tau_{i_1p},~\forall~t \in C,~p \in P_t \cap P_\tau, ~i_1,i_2 \in N^-_{p}~\text{with}~i_1 \neq i_2.
\end{align} 
For each $p \in P_{\tau}$ and $i_1, i_2 \in N_p^-$ with $i_1 \neq i_2$, by summing \eqref{cons:tp-au-xy3} for $t \in T_p \cap C$, we obtain 
	$ {x}_{i_1p}^\tau (\sum_{t \in T_p \cap C} \bar{x}_{i_2p}^t)={x}_{i_2p}^\tau (\sum_{t \in T_p \cap C} \bar{x}_{i_1p}^t)$,
	which, together with \eqref{cons:tp-au-xy2}, implies ${x}_{i_1p}^\tau(y_{i_2 p}-x_{i_2p}^\tau)= {x}_{i_2p}^\tau(y_{i_1 p}-x_{i_1p}^\tau)$, or equivalently, ${x}_{i_1p}^\tau y_{i_2 p}= {x}_{i_2p}^\tau y_{i_1 p}$.
	As a result, \eqref{cons:tp-au-xy1-tau} can be equivalently removed from problem \eqref{prob:pooling-TP-augmenting}.
Substituting \eqref{cons:tp-au-xy1} with \eqref{cons:tp-au-xy3} and removing \eqref{cons:tp-au-xy1-tau}, we obtain the following \LP problem:
\begin{align}\label{prob:pooling-TP-augmenting-LP}
	\tag{$\text{TP}_{\text{L}}(C; \tau)$}
	\min_{x^\tau,\,y^\tau}\ \left\{ \sum_{p \in P_\tau} \sum_{i \in N_p^-} c_{ip} x^\tau_{ip}  + \sum_{i \in N^-_\tau} c_{i\tau} y_{i\tau} : 
	\eqref{cons:tp-au-source-pool-capacity}\text{--}\eqref{cons:tp-au-terminal-attributes-max},~
	\eqref{cons:tp-au-xy2}\text{--}\eqref{cons:tp-au-range-y},~\eqref{cons:tp-au-xy3}\right\}.
\end{align}

\begin{theorem}\label{Thm1}
	Problems \eqref{prob:pooling-TP-augmenting} and \eqref{prob:pooling-TP-augmenting-LP} are equivalent.
\end{theorem}

\cref{Thm1} implies that to augment an existing feasible solution of \eqref{prob:pooling-TP-restricted}  and obtain a better solution for  \TPrestricted{$C \cup \{\tau\}$}, one can solve the \LP augmentation problem \eqref{prob:pooling-TP-augmenting-LP}, which is easier to solve than the \NLP  augmentation problem \eqref{prob:pooling-TP-augmenting}.

\subsubsection{Analyzing the relations among the augmentation problems and closing the open question in \cite{Gupte2017}}

Note that given a feasible solution $(x^C, y^C)$ of \eqref{prob:pooling-TP-restricted}, we can iteratively augment it until $C = T$, in order to obtain a high-quality solution for problem \eqref{prob:pooling-TP}. 
The following proposition shows that, given a fixed $\tau \in T$, the optimal value of augmentation problem \eqref{prob:pooling-TP-augmenting-LP} is monotonically nondecreasing with respect to the subset $C$. 
\begin{proposition}\label[proposition]{prob:minkbob}
	Given two subsets $C, C' \subseteq T$ with $C \subseteq C' $ and  $\tau \in T\backslash C'$, let 
	$(\hat{x}^{C'}, \hat{y}^{C'})$ be a feasible solution of \TPrestricted{$C'$} (iteratively) augmented from the feasible solution $(\bar{x}^{C}, \bar{y}^{C})$ of \eqref{prob:pooling-TP-restricted}, {that is,}
	\begin{equation}\label{tmpeq2}
		\begin{aligned}
			&   \hat{x}_{ip}^t= \bar{x}_{ip}^t, \ \forall \ t \in C, \ p \in P_t, \ i \in N^-_p,\quad
			\hat{y}_{it}=\bar{y}_{it},~\forall~t \in C,~i \in N_{t}^-.
			\end{aligned}
		\end{equation}
		Let $o^{C,\tau}$ be the optimal value  of the augmentation problem \eqref{prob:pooling-TP-augmenting-LP} associated with $(\bar{x}^{C}, \bar{y}^{C})$, and
		$\hat{o}^{C',\tau}$ be the objective value  of any feasible solution of the augmentation problem \TPaugmentL{$C'$}{$\tau$} associated with $(\hat{x}^{C'}, \hat{y}^{C'})$.
		Then, 
	$o^{C, \tau} \leq \hat{o}^{C', \tau} $.
	Moreover, if $\hat{o}^{C',\tau}$  is the optimal value of the augmentation problem \TPaugmentL{$C'$}{$\tau$} associated with $(\hat{x}^{C'}, \hat{y}^{C'})$ and $o^{C, \tau} = 0$, then {$\hat{o}^{C', \tau} = 0$}.
\end{proposition}
\begin{proof}
	Letting $(\check{x}^\tau, \check{y}^\tau)$ be any feasible solution of the augmentation problem \TPaugmentL{$C'$}{$\tau$}, and
	$(\tilde{x}^\tau, \tilde{y}^\tau)$ be defined as $\tilde{x}^\tau= \check{x}^\tau$ and
	\begin{equation*}
		\begin{aligned}
			& \tilde{y}_{i\tau} = \check{y}_{i\tau} ,\ \forall \ i \in N^-_\tau , \quad 
			\tilde{y}_{ip} = \sum_{t \in {T_p\cap C}} \bar{x}_{ip}^t + \check{x}_{ip}^\tau ,\ \forall \ p \in P_\tau ,~ i \in N^-_p. 
		\end{aligned}
	\end{equation*}
	To prove the first part, it suffices to prove that  $(\tilde{x}^\tau, \tilde{y}^\tau)$ is a feasible solution of problem   \eqref{prob:pooling-TP-augmenting-LP}.
	By the definition of $(\tilde{x}^\tau, \tilde{y}^\tau)$, $C \subseteq C'$, and the feasibility of $(\check{x}^\tau, \check{y}^\tau)$ for \TPaugmentL{$C'$}{$\tau$},
	constraints \eqref{cons:tp-au-terminal-capacity}, \eqref{cons:tp-au-arc-capacity-y}, \eqref{cons:tp-au-flow-equation}, \eqref{cons:tp-au-terminal-attributes-max}, \eqref{cons:tp-au-xy2}, \eqref{cons:tp-au-range-x}, \eqref{cons:tp-au-range-y}, and \eqref{cons:tp-au-xy3} of problem \eqref{prob:pooling-TP-augmenting-LP} hold at $(\tilde{x}^\tau, \tilde{y}^\tau)$.
	From \eqref{tmpeq2}, 
	the remaining constraints \eqref{cons:tp-au-source-pool-capacity} and
	\eqref{cons:tp-au-arc-capacity-x}  in problem \eqref{prob:pooling-TP-augmenting-LP} are implied by the corresponding constraints in problem \TPaugmentL{$C'$}{$\tau$}, and thus also hold at $(\tilde{x}^\tau, \tilde{y}^\tau)$.
	The second part follows from the fact that $(x^\tau, y^\tau)$ defined by $x^\tau=\boldsymbol{0}$, $y_{i\tau}=0$ for $i \in N_\tau^-$, and $y_{ip}=\sum_{t \in T_p \cap {C'}}{\hat{x}}_{ip}^t$ for $p \in P_\tau$ and $i \in N_p^-$ is a feasible solution of  \TPaugmentL{$C'$}{$\tau$} with an objective value of $0$.
	\Halmos
\end{proof}

The following proposition provides a lower bound for the objective value of the solution augmented from a feasible solution $(\bar{x}^C, \bar{y}^C)$ of the restriction problem \eqref{prob:pooling-TP-restricted}.
\begin{proposition}\label[proposition]{theorem:lower-bound}
	Given a subset $C \subseteq T$,  
	let $(\bar{x}^C, \bar{y}^C)$ be a feasible solution of the restriction problem \eqref{prob:pooling-TP-restricted} with the objective value $o^C$,
	and for each $t \in T\backslash C$, let $o^{C,t}$ be the optimal value of the augmentation problem \TPaugmentL{$C$}{$t$}.
	Denote 
	$(\hat{x}, \hat{y})$ as a feasible solution of \eqref{prob:pooling-TP} with the objective value $o^{C,*}$ (iteratively) augmented from the feasible solution $(\bar{x}^{C}, \bar{y}^{C})$ of \eqref{prob:pooling-TP-restricted} with the terminals in $T\backslash C$ (that is,  \eqref{tmpeq2} holds).
	Then, it follows that
	\begin{equation}
		\begin{aligned}
			& o^{C,*} \geq o^C + \sum_{t \in T\backslash C} o^{C,\,t}.
		\end{aligned}
	\end{equation}
\end{proposition}
\begin{proof}
	From \eqref{tmpeq2}, we have
	\begin{align*}
	o^{C,*} 
	&= \sum_{t \in T} \left(\sum_{p \in P_t} \sum_{i \in N_p^-} c_{ip} \hat{x}^t_{ip}
	+ \sum_{i \in N^-_t} c_{it} \hat{y}_{it} \right) \\
	&= \sum_{t \in C} \left(\sum_{p \in P_t} \sum_{i \in N_p^-} c_{ip} \hat{x}^t_{ip}
	+ \sum_{i \in N^-_t} c_{it} \hat{y}_{it} \right) + \sum_{t \in T \backslash C}
	\left(\sum_{p \in P_t} \sum_{i \in N_p^-} c_{ip} \hat{x}^t_{ip}
	+ \sum_{i \in N^-_t} c_{it} \hat{y}_{it} \right) \\
	&= \sum_{t \in C} \left(\sum_{p \in P_t} \sum_{i \in N_p^-} c_{ip} \bar{x}^t_{ip}
	+ \sum_{i \in N^-_t} c_{it} \bar{y}_{it} \right) + \sum_{t \in T \backslash C}
	\left(\sum_{p \in P_t} \sum_{i \in N_p^-} c_{ip} \hat{x}^t_{ip}
	+ \sum_{i \in N^-_t} c_{it} \hat{y}_{it} \right) \\
	&= o^C + \sum_{t \in T \backslash C}
	\left(\sum_{p \in P_t} \sum_{i \in N_p^-} c_{ip} \hat{x}^t_{ip}
	+ \sum_{i \in N^-_t} c_{it} \hat{y}_{it} \right).
	\end{align*}
	It suffices to prove that for any $\tau \in T\backslash C$, it follows
 	\begin{equation}\label{cond-each-t-0}
		\hat{o}^\tau := \sum_{p \in P_\tau} \sum_{i \in N_p^-} c_{ip} \hat{x}^\tau_{ip}  + \sum_{i \in N^-_\tau} c_{i\tau} \hat{y}_{i\tau} \ge o^{C,\tau}.
	\end{equation}
	Consider the subproblem \TPaugmentL{$T \backslash \{\tau\}$}{$\tau$}  associated with point
	$(\bar{x}^{T \backslash \{\tau\}} ,\bar{y}^{T \backslash \{\tau\}} )$ where $(\bar{x}^{T \backslash \{\tau\}} ,\bar{y}^{T \backslash \{\tau\}} )$  is defined in \eqref{tmpeq}.
	Then, the point $(\tilde{x}^\tau, \tilde{y}^\tau)$ defined by
	\begin{equation*}
		\begin{aligned}
			\tilde{x}_{ip}^\tau = \hat{x}_{ip}^\tau ,\ \forall \ p \in P_\tau ,~ i \in N^-_p, \quad \tilde{y}_{i\tau} = \hat{y}_{i\tau} ,\ \forall \ i \in N^-_\tau , \quad 
			\tilde{y}_{ip} = \sum_{t \in {T_p}} \hat{x}_{ip}^t ,\ \forall \ p \in P_\tau ,~ i \in N^-_p, 
		\end{aligned}
	\end{equation*}
	must be a feasible solution of \TPaugmentL{$T \backslash \{\tau\}$}{$\tau$} with an objective value $\hat{o}^\tau$.
	Therefore, letting $C' = T\backslash \{\tau\}$, 
	it follows $C \subseteq C'$, and then by \cref{prob:minkbob}, we obtain $\hat{o}^\tau \geq o^{C,\tau}$.
	This completes the proof.\Halmos
\end{proof}

Setting $C= \varnothing$ in \cref{theorem:lower-bound}, we can provide a lower bound for problem \eqref{prob:pooling-TP} by solving the \LP  problems \TPrestricted{$\{t\}$} for $t \in T$.
\begin{corollary}\label[corollary]{theorem:single-subset}
	Let $o^*$ and $o^t$ be the optimal values of \eqref{prob:pooling-TP} and \TPrestricted{$\{t\}$} (where $t \in T$), respectively. 
	Then $o^* \ge \sum_{t \in T} o^{t}$.
\end{corollary}

It is known that the trivial solution $(x,y)= (\boldsymbol{0}, \boldsymbol{0})$ is a feasible solution of the pooling problem  \eqref{prob:pooling-TP} with an objective value of zero; however, whether checking the triviality of a pooling problem instance---determining whether the optimal value is zero---can be achieved in polynomial time is still an open question \citep[Remark 2.2]{Gupte2017}. 
Based on \cref{corollary:tp-tau,theorem:single-subset}, and the fact that \eqref{prob:pooling-TP-restricted} with $C = \{\tau\}$ is an \LP problem, 
we can provide a positive answer to this open question.
\begin{theorem}
	Let $o^*$ be the optimal value of problem \eqref{prob:pooling-TP}.
	Then checking whether $o^* = 0$ can be done in polynomial time.
\end{theorem}
\begin{proof}
	To evaluate whether $o^* = 0$, we first solve the single-terminal problem \TPrestricted{$\{t\}$} for all $t \in T$ to obtain optimal values $\{o^t\}_{t \in T}$, 
	and then consider the following two cases:
	\begin{itemize}
		\item[(i)] If $o^{t_0} < 0$ holds for some $t_0 \in T$, then from \cref{corollary:tp-tau}, we obtain $o^* \le o^{t_0} < 0$. 
		\item[(ii)] Otherwise, from \cref{theorem:single-subset}, $o^* \ge \sum_{t \in T} o^{t} \ge 0$ holds, which, together with ${o^*} \le 0$ (from \cref{corollary:tp-tau}), implies that $o^* = 0$. 
	\end{itemize}	
	Since the \LP problem \TPrestricted{$\{t\}$} can be solved in polynomial time, 
 	checking whether $o^* = 0$ can be accomplished in polynomial time. 	\Halmos
\end{proof}

	\section{The dive-and-fix framework}
\label{sect:heuristic}

In this section, we first develop a dive-and-fix heuristic algorithm 
that starts from the all-zero trivial solution 
and iteratively augments the current solution by adding a new terminal node selected according to a greedy strategy
until all terminal nodes are included.
We then incorporate the beam-search strategy to retain multiple promising candidate solutions at each iteration, leading to a beam-search enhanced dive-and-fix algorithm that can usually find a high-quality solution for the pooling problem.
Finally, we also analyze the complexity of the proposed dive-and-fix algorithms and compare them with the state-of-the-art construction heuristic algorithm of \citet{Alfaki2014}.

\subsection{The greedy based dive-and-fix algorithm}
\label{subsect:dive-and-fix}

Based on the results established in \cref{sect:diving-description}, we can design a greedy based heuristic algorithm, which starts with $C:=\varnothing$ and the trivial solution $(\boldsymbol{0}, \boldsymbol{0})$ and iteratively augments the incumbent solution  by solving problem \eqref{prob:pooling-TP-augmenting-LP} corresponding to terminal $\tau \in T\backslash C$ until all candidate terminals have been considered,  for solving the pooling problem \eqref{prob:pooling-TP}. 
Specifically, letting $(x^C,y^C)$ be the incumbent solution encountered in an iteration where $C \subseteq T$, then we attempt to find a terminal that leads to the best objective improvement: 
\begin{equation}\label{eq:bf}
	\tau_{\min} \in \argmin_{\tau\in T\backslash C} {o}^{C,\tau},
\end{equation}
where ${o}^{C,\tau}$ is the optimal value of the augmentation problem \eqref{prob:pooling-TP-augmenting-LP} for $\tau \in T\backslash C$.
Subsequently, we construct an improved feasible solution $(\tilde{x}^{C\cup \{\tau_{\min}\}}, \tilde{y}^{C\cup\{\tau_{\min}\}})$ ({feasible for problem \TPrestricted{$C \cup \{\tau_{\min}\}$}}):
\begin{equation}
	\label{tmpeq1}
	\begin{aligned}
		& 
		\tilde{x}_{ip}^t = \bar{x}_{ip}^t, \ \forall \ t \in C, \ p \in P_t, \ i \in N^-_p,\quad
		\tilde{x}_{ip}^{\tau_{\min}} = \hat{x}_{ip}^{\tau_{\min}}, \ \forall \ p \in P_{\tau_{\min}}, \ i \in N^-_p,~ \\
		& 
		\tilde{y}_{ip}=  \sum_{t \in T_p \cap (C \cup \{\tau_{\min}\})} \tilde{x}_{ip}^t ,~\forall~ p \in P_{C \cup \{\tau_{\min}\}}, ~i \in N_{p}^-,~\quad
		\tilde{y}_{it}=\bar{y}_{it},~\forall~t \in C,~i \in N_{t}^-, \\
		&
		\tilde{y}_{i\tau_{\min}}=\hat{y}_{i\tau_{\min}},~\forall~i \in N_{\tau_{\min}}^-, 
	\end{aligned}
\end{equation}
where $(\hat{x}^{\tau_{\min}}, \hat{y}^{\tau_{\min}})$ is an optimal solution of problem  \TPaugmentL{$C$}{$\tau_{\min}$},
and update $(\bar{x}^C, \bar{y}^C) \leftarrow (\tilde{x}^{C \cup \{\tau_{\min}\}},\tilde{y}^{C \cup \{\tau_{\min}\}})$ and $C \leftarrow C \cup \{\tau_{\min}\}$.
The procedure is repeated until all terminals have been considered.

\cref{alg:heuristic_no_sorted_mc} summarizes the above dive-and-fix heuristic algorithm for the pooling problem \eqref{prob:pooling-TP}. 
Note that in step 6, if ${o}^{C,\tau}=0$, then by \cref{prob:minkbob}, the optimal value of the augmentation problems corresponding to  terminal $\tau$ in the future iterations must be $0$. 
This implies that augmenting the solution by considering terminal $\tau$ cannot lead to a better feasible solution, and therefore we omit it in the future iterations.
\begin{algorithm}[t]
	\caption{The greedy based dive-and-fix heuristic algorithm for the pooling problem}
	\label{alg:heuristic_no_sorted_mc}

	Let $C\leftarrow \varnothing$, $\tilde{T} \leftarrow T \backslash C$, $(\bar{x}^C, \bar{y}^C) \leftarrow (\boldsymbol{0}, \boldsymbol{0})$, and $o^C\leftarrow 0$\;

	\While{$\tilde{T} \neq \varnothing$}{
		Set $\tau_{\min}\leftarrow -1$ and ${o}^{{\min}}\leftarrow0$\;
		\For{$\tau \in \tilde{T}$}{
			Solve \eqref{prob:pooling-TP-augmenting-LP} to obtain an optimal solution $(\hat{x}^\tau, \hat{y}^\tau)$ with the objective value ${o}^{C,\tau}$\;
			If ${o}^{C,\tau} = 0$, set {$\tilde{T}\leftarrow \tilde{T}\backslash \{\tau\}$}\;
			If ${o}^{C,\tau} < {o}^{{\min}} $, update $\tau_{\min}\leftarrow \tau$ and $ {o}^{{\min}} \leftarrow {o}^{C,\tau} $\; 
		}
		\eIf{$ o^{\min} <0$}
		{ Set $(\bar{x}^C,\bar{y}^C)\leftarrow (\tilde{x}^{C\cup \{\tau_{\min}\}}, \tilde{y}^{C\cup\{\tau_{\min}\}})$ (defined in \eqref{tmpeq1}), $o^C\leftarrow o^C+{o}^{C,\tau_{\min}} $, $C\leftarrow C\cup \{ \tau_{\min} \}$, and $\tilde{T} \leftarrow \tilde{T}\backslash \{\tau_{\min}\}$\;}
		{
			{\bf Stop} with the feasible solution $(\bar{x}^C,\bar{y}^C)$ of value $o^C$\;
		}
	}
	\Return $(\bar{x}^C,\bar{y}^C)$ with objective value $o^C$\;

\end{algorithm}

\begin{remark}
	The {terminal-selection} rule {adopted} in \cref{alg:heuristic_no_sorted_mc} is   the best-objective rule in \eqref{eq:bf}. %
	In addition to this rule, other terminal-selection rules can be used.
	In \appref{appendix-df-comparison}, we introduce three alternative terminal-selection rules and report computational results comparing the performance of the proposed dive-and-fix algorithms with these four rules.
	The results show that the dive-and-fix algorithm with the best-objective rule generally outperforms those with the other three alternatives.   
\end{remark}

\subsection{The beam-search enhanced dive-and-fix algorithm}
\label{subsect:beam-rollout-fast-cross}

The dive-and-fix procedure in \cref{alg:heuristic_no_sorted_mc} employs a greedy  strategy, retaining a single-candidate solution at each iteration and augmenting it by appending the terminal that yields the greatest objective improvement.
Although the selection of the terminal is the best choice in the current iteration, it may overlook the effect in subsequent iterations; a terminal that yields the best objective improvement in the current iteration may not ultimately lead to a better overall solution.
To overcome this weakness,
below we propose to incorporate the beam-search strategy
\citep{Russell2010} into the dive-and-fix framework to enhance the capability of the algorithm in finding a high-quality solution for the pooling problem \eqref{prob:pooling-TP0}.

The beam-search strategy is a variant of the greedy strategy but keeps multiple candidate solutions in each iteration.
More specifically, rather than retaining only one augmented solution at the end of each iteration,  the beam-search strategy retains at most the $\gamma$ best augmented solutions (in terms of the objective value).
Here, $\gamma$ is a predetermined value.
When $\gamma=1$, the beam-search strategy is equivalent  to the greedy strategy;
when $\gamma \geq 2$, it further considers suboptimal candidate solutions in each iteration, and usually performs better than the greedy strategy (intuitively, the larger $\gamma$ is, the better).
Due to this advantage, the beam-search strategy has been widely applied to various combinatorial optimization problems, such as the scheduling problem \citep{SabuncuogluBayiz1999,Mcwilliams2012}, the circular packing problem \citep{Akeb2009}, the container loading problem \citep{Araya2014}, and the maritime inventory routing problem \citep{Sanghikian2026}.

Next, we apply the beam-search strategy within the dive-and-fix framework for the pooling problem.
At each iteration, we maintain a beam set $\mathcal{B}$ with a size $\gamma$ of promising partial solutions.
Each state $b\in\mathcal{B}$ is represented by a fixed-terminal subset $C_b\subseteq T$, a feasible solution $(\bar{x}^{C_b},\bar{y}^{C_b})$ of \TPrestricted{$C_b$}, 
a candidate-terminal subset $T_b$ (in which the terminals have not been considered),
denoted as $b=[C_b,T_b,(\bar{x}^{C_b},\bar{y}^{C_b})]$.
These partial solutions are enhanced by appending a new terminal through solving the augmentation problems of the form \eqref{prob:pooling-TP-augmenting-LP}.
Specifically, for each state $b \in \mathcal{B}$ and 
each terminal $\tau\in T_b$, we solve the augmentation problem \TPaugmentL{$C_b$}{${\tau}$} to obtain an optimal solution $(\hat{x}^\tau,\hat{y}^\tau)$, and apply \eqref{tmpeq-better-solution} with $C=C_b$ to derive a feasible solution $(\tilde{x}^{C_b\cup \{\tau\}},\tilde{y}^{C_b \cup \{\tau\}})$ for problem \TPrestricted{$C_b\cup \{\tau\}$} (which is better than $(\bar{x}^{C_b},\bar{y}^{C_b})$ in terms of providing a better objective value).
With this solution, we obtain a new state $[C_b\cup \{\tau\},T_b\backslash \{\tau\},(\tilde{x}^{C_b\cup\{\tau\}},\tilde{y}^{C_b\cup \{\tau\}})]$.
Let {$\left\{[C_b\cup \{\tau\},T_b\backslash \{\tau\},(\tilde{x}^{C_b\cup\{\tau\}},\tilde{y}^{C_b\cup \{\tau\}})]:~ \forall~ b \in \mathcal B ,~ \tau \in T_b\right\}$} be all such newly constructed states, and 
$\tilde{o}_b^\tau = { \sum_{t \in C_b \cup \{\tau\}} \left(\sum_{p \in P_t} \sum_{i \in N_p^-} c_{ip} \tilde{x}^t_{ip}  + \sum_{i \in N^-_t} c_{it} \tilde{y}_{it} \right)}$ be the objective value associated with the solution $(\tilde{x}^{C_b\cup \{\tau\}},\tilde{y}^{C_b \cup \{\tau\}})$.
Among these newly generated states, we retain the $\gamma$ most promising ones (if they exist),  namely, those with the smallest objective values  $\tilde{o}_b^\tau $,
and use them to update the new beam set $\mathcal B$ for the next iteration.
The process is repeated  until all terminals are considered (i.e., $T_b=\varnothing$) for every  state $b \in \mathcal{B}$.  
{Finally, the solution with the smallest objective value among all states $b\in\mathcal{B}$ is selected as the final output.}

The above beam-search strategy maintains $\gamma$ candidate states (corresponding to partial solutions) in each iteration and therefore opens up the possibility of detecting better solutions than the greedy strategy in \cref{alg:heuristic_no_sorted_mc}.
These candidate solutions  are determined only by the local information
in the current iteration (i.e., the smaller the objective value $\tilde{o}_b^\tau$ after augmenting a new terminal by augmentation problem \eqref{prob:pooling-TP-augmenting-LP}, the better), 
and may overlook the effect of further iterations. 
In order to filter more promising candidate states that ultimately lead to a better solution for problem \eqref{prob:pooling-TP}, 
we temporarily keep, for each $b\in \mathcal{B}$, the $\nu$ most promising states in {$\left\{[C_b\cup \{\tau\},T_b\backslash \{\tau\},(\tilde{x}^{C_b\cup\{\tau\}},\tilde{y}^{C_b\cup \{\tau\}})]:~ \forall~ \tau \in T_b\right\}$}, 
denoted by $\mathcal D_b$, 
apply \cref{alg:heuristic_no_sorted_mc} to evaluate the objective values of the final states after further augmentations (called \emph{rollout evaluation}), and choose $\gamma$ states (if they exist) for the next iteration based on these objective values.
Specifically, 
for each $[C_b\cup \{\tau\},T_b\backslash \{\tau\},(\tilde{x}^{C_b\cup\{\tau\}},\tilde{y}^{C_b\cup \{\tau\}})] \in \mathcal{D} := \cup_{b \in \mathcal{B}}\mathcal D_b$
, we set $C \leftarrow C_b\cup \{\tau\}$, $\tilde{T}\leftarrow T_b\backslash \{\tau\}$, 
$(\bar{x}^C, \bar{y}^C) \leftarrow (\tilde{x}^{C_b\cup \{\tau\}},\tilde{y}^{C_b \cup \{\tau\}})$, and $o^C\leftarrow \tilde{o}_b^\tau$ in step 1 of \cref{alg:heuristic_no_sorted_mc}, and run steps 2--12 of \cref{alg:heuristic_no_sorted_mc} to obtain a final solution {{$({x}', {y}')$}} of problem \eqref{prob:pooling-TP} with a corresponding objective value $f_b^\tau$.
We retain at most $\gamma$ promising candidate solutions in $\mathcal D$,
namely those with the smallest objective values  {$f_b^\tau$.}
In this strategy, the candidate states filtered in each iteration not only consider the local information provided by the augmented states, but also take the effect of the final solution into consideration.
As will be  shown in our computational results, this strategy enables the proposed dive-and-fix algorithm to find a much better solution for the pooling problem \eqref{prob:pooling-TP}.

\begin{algorithm}[t]
    \caption{The beam-search enhanced dive-and-fix algorithm for the pooling problem}
    \label{alg:beam}

    Let $\mathcal B \leftarrow \{[\varnothing,T,(\boldsymbol{0}, \boldsymbol{0})]\}$\;
    Set $(x^*, y^*) \leftarrow (\boldsymbol{0}, \boldsymbol{0})$ and $o^* \leftarrow 0$\;

    \While{there exists $b \in \mathcal{B}$ such that $T_b \ne \varnothing$}{
        \For{$b \in \mathcal B$ and $\tau \in T_b$}{

                	Solve \TPaugmentL{$C_b$}{$\tau$} to obtain an optimal solution $(\hat{x}^\tau,\hat{y}^\tau)$ with an objective value of ${o}^{C_b,\tau}$\;
                	 \eIf{${o}^{C_b,\tau}=0$}{
                	 	{Update $T_b \leftarrow T_b \backslash \{\tau\}$}\;
                	 }
                	 {
                	 	 Apply  \eqref{tmpeq-better-solution} to construct a feasible solution $(\tilde{x}^{C_b\cup\{\tau\}},\tilde{y}^{C_b\cup\{\tau\}})$ of problem \TPrestricted{$C_b\cup \{\tau\}$} with an objective value of $\tilde{o}_b^\tau$\;
                	 	}

        }
        Set $\mathcal D \leftarrow \varnothing$\;
        \For{$b \in \mathcal{B}$}{
        {Choose $\mathcal{D}_b \subseteq \left\{[C_b\cup \{\tau\},T_b\backslash \{\tau\},(\tilde{x}^{C_b\cup\{\tau\}},\tilde{y}^{C_b\cup \{\tau\}})]:~\forall~\tau\in T_b\right\}$ that
        	contains $\min\{\nu,|T_b|\}$ states with the smallest values of $\tilde{o}_b^\tau$}\;
        Update $\mathcal{D} \leftarrow \mathcal{D} \cup \mathcal{D}_b$\;
    	}	

        \For{{$[C_b\cup \{\tau\},T_b\backslash \{\tau\},(\tilde{x}^{C_b\cup\{\tau\}},\tilde{y}^{C_b\cup \{\tau\}})] \in \mathcal{D}$}}{
        	Set $C \leftarrow C_b\cup \{\tau\}$, $\tilde{T}\leftarrow T_b\backslash \{\tau\}$, 
        	$(\bar{x}^C, \bar{y}^C) \leftarrow (\tilde{x}^{C_b\cup \{\tau\}},\tilde{y}^{C_b \cup \{\tau\}})$, and $o^C\leftarrow \tilde{o}_b^\tau$ in step 1 of \cref{alg:heuristic_no_sorted_mc}\;
            Apply \cref{alg:heuristic_no_sorted_mc} to obtain a feasible solution {$({x}', {y}')$}
            with an objective value of $f^\tau_b$\;
            \If{$f^\tau_b < o^*$}{
                Update $(x^*, y^*) \leftarrow ({x}', {y}')$ and $o^* \leftarrow f^\tau_b$\;
            }
        }

        {Update  $\mathcal{B}$ to be a set of 
      	$\min\{\gamma,|\mathcal{D}|\}$ states in $\mathcal{D}$ with the smallest values of $f_b^\tau$}\;

    }
    \Return $(x^*, y^*)$  with objective value $o^*$\;
\end{algorithm}

\cref{alg:beam} summarizes the details of the beam-search enhanced dive-and-fix framework.
In step 1 of \cref{alg:beam}, we  initialize the trivial state where no terminal is considered, and include it into the beam set $\mathcal B$.
We use $(x^*, y^*)$ and $o^*$ to keep track of the best incumbent solution and the corresponding objective value, and initialize them as   
$(\boldsymbol{0}, \boldsymbol{0})$ and $0$, respectively.
In steps 3--19, we {expand the states} $b \in \mathcal B$ to {newly generated states}, each of which considers one more terminal compared with its parent state. 
{In particular,}
in steps 4--13, for each state $b \in \mathcal{B}$, we expand it  to new states by solving the augmentation problem \TPaugmentL{$C_b$}{$\tau$} for each $\tau \in T_b$, and select the $\nu$ best ones for further expansion.
In step 7,  if the optimal value ${o}^{C_b,\tau}$ of the augmentation problem \TPaugmentL{$C_b$}{$\tau$} is $0$, then by \cref{prob:minkbob}, the objective value of the augmentation problems associated with terminal $\tau$ for any state generated by  state $b$ remains $0$, and therefore, we may remove $\tau$ from $T_b$ in further iterations.
In steps 14--19, we apply \cref{alg:heuristic_no_sorted_mc} to filter the $\gamma$ most promising states that will be considered in the subsequent iterations. 
The best incumbent solution is updated in step 18.

Using  \Cref{theorem:lower-bound}, 
we can compute a lower bound $\ell_b := \sum_{t \in C_b} (\sum_{p \in P_t} \sum_{i \in N_p^-} c_{ip} \bar{x}^t_{ip}  + \sum_{i \in N^-_t} c_{it} \bar{y}_{it} ) + \sum_{\tau \in T_b} {o}^{C_b,\tau}$ for state $b$ in steps {4--9} of \cref{alg:beam}.
If such a lower bound is not smaller than $o^*$, then further exploring this state cannot improve upon the current best solution, and  therefore, we may remove state $b$ from the beam set $\mathcal{B}$.
This avoids spending unnecessary computational efforts on solving \LP problems in {subsequent iterations}.

\subsection{Complexity analysis}
\label{subsub:complexity}
Both \cref{alg:heuristic_no_sorted_mc,alg:beam} require solving augmentation problems of the form \eqref{prob:pooling-TP-augmenting-LP}.
Each such problem has a much smaller problem size than the original TP formulation \eqref{prob:pooling-TP0}.
Indeed,  letting  $G_\tau=(N_\tau,A_\tau)$, 
where $N_\tau=S_\tau\cup P_\tau\cup\{\tau\}$ 
and $A_\tau=\{(i,j)\in A: j \in P_\tau\cup\{\tau\}, i \in N^-_j\}$, 
then both numbers of {variables} and linear constraints are $\mathcal{O}(|A_\tau|)$ and 
$\mathcal{O}(|N_\tau|+|A_\tau|+|K|)$, respectively (here we do not count the two-variable equality constraints in \eqref{cons:tp-au-xy3}, because they can be removed using the presolve technique described in \citep[Section 4.5]{Achterberg2020}). 
In contrast, the numbers of {variables} and constraints in   \eqref{prob:pooling-TP0} are 
$\mathcal{O}(\sum_{\tau \in T}(|P_\tau|+|A_\tau|))$ and 
$\mathcal{O}(|N|+|T||K|+\sum_{\tau \in T}(|P_\tau|+|A_\tau|))$, respectively.
This, together with the fact that only linear constraints are involved, makes such \LP  problems \eqref{prob:pooling-TP-augmenting-LP} much more computationally solvable than the nonconvex nonlinear problem \eqref{prob:pooling-TP0}.

We next analyze the numbers of \LP augmentation subproblems \eqref{prob:pooling-TP-augmenting-LP} solved by  \cref{alg:heuristic_no_sorted_mc,alg:beam}.
For \cref{alg:heuristic_no_sorted_mc}, in each iteration, 
the algorithm solves \eqref{prob:pooling-TP-augmenting-LP} for every terminal in $\tilde{T}$ 
and removes at least one terminal from $\tilde{T}$ in steps 4--7. 
Therefore, in iteration $\ell$, it solves at most $n-\ell+1$ augmentation subproblems, where $n := |T|$.
Combining this with the fact that there are at most $n$ iterations before all terminals have been considered,
the total number of \LP subproblems solved by \cref{alg:heuristic_no_sorted_mc} must be upper bounded by
\begin{equation}\label{Maxiter1}
  \text{MaxLP}_1:=\frac{n(n+1)}{2}.
\end{equation}
Note that, however, using \cref{prob:minkbob}, step 6 may allow multiple terminals to be removed from 
$\tilde{T}$ within a single iteration. 
This implies the number of \LP subproblems solved in practice may be much smaller than this upper bound;
see \cref{subs:reduce}.

For \cref{alg:beam}, we divide the solved \LP augmentation subproblems of the form \eqref{prob:pooling-TP-augmenting-LP} into two categories:
{those solved in steps 4--9 and those solved by \cref{alg:heuristic_no_sorted_mc} when it is invoked in steps~14--18}.
Similar to the analysis of steps 4--7 in \cref{alg:heuristic_no_sorted_mc}, in iteration $\ell$ of \cref{alg:beam}, steps 4--9 require solving $ \gamma(n-\ell+1)$ \LP subproblems.
Note that the subset $\mathcal{D}$ constructed by steps 11--13 satisfies $|\mathcal{D}|\leq \nu  \gamma$, implying that the number of invocations of \cref{alg:heuristic_no_sorted_mc} in steps 14--16  in a single iteration of \cref{alg:beam} is at most $\nu \gamma$.
In iteration $\ell$, a child state generated in iteration $\ell$ has $n-\ell$ unconsidered terminals, 
and therefore, for a single state in $\mathcal{D}$, the number of \LP subproblems solved by \cref{alg:heuristic_no_sorted_mc} is at most $(n-\ell)(n-\ell+1)/{2}$.
This indicates that in iteration $\ell$, the number of \LP subproblems solved in steps 14--18 is at most 
$\gamma \nu  (n-\ell)(n-\ell+1)/{2}$.
Consequently, {the total number of \LP subproblems solved by \cref{alg:beam} is upper bounded by}
\begin{equation}\label{Maxiter2}
     \text{MaxLP}_2:=\sum_{\ell=1}^{n}
    \left[
         \gamma(n-\ell+1)
        +\gamma\nu \frac{(n-\ell)(n-\ell+1)}{2}
    \right] 
    =
    \frac{\gamma n (n+1)}{2}
    +\frac{\gamma \nu (n-1)n(n+1)}{6}.
\end{equation}
In practice, since 
steps~6--7 may eliminate multiple terminals from consideration in subsequent iterations and \cref{alg:heuristic_no_sorted_mc} usually requires solving much fewer LP subproblems, the number of \LP subproblems solved by \cref{alg:beam} in practice is typically far below this upper bound; 
see \cref{subs:reduce}.

\subsection{Comparison with the construction heuristic algorithm of \citet{Alfaki2014}}

It is worth remarking that \cite{Alfaki2014} also developed a construction heuristic algorithm based  on P/PQ formulations that iteratively augments a current solution (that considers only a subset of terminals) by incorporating one additional terminal at a time using a predetermined ordering.
The construction heuristic algorithm of  \cite{Alfaki2014} first solves a single-terminal problem for each terminal 
and orders the terminals in nondecreasing order of the resulting objective values.
Then, starting from the all-zero trivial solution, it iteratively augments the current solution by solving an augmentation subproblem that incorporates the next terminal in the predetermined ordering.
For completeness, we provide  the details of the construction heuristic algorithm of \cite{Alfaki2014} in \appref{appendix-nlp-comparison}.

Different from our proposed dive-and-fix approach, the approach of \cite{Alfaki2014} is based on the P/PQ formulation \citep{Haverly1978,Tawarmalani2002} and in each iteration, the augmentation subproblem is a nonconvex NLP problem, which could be computationally demanding.  
In contrast, the proposed dive-and-fix algorithm is based on the TP formulation, which, compared with the one in \cite{Alfaki2014}, can still guarantee to return a feasible solution for problem  \eqref{prob:pooling-TP} {while requiring} solving \LP augmentation problems of the form \eqref{prob:pooling-TP-augmenting-LP} in each iteration, thereby making it run very efficiently in practice; see the computational results in the next section.
Moreover, the computational efficiency of solving the LP augmentation problems in the proposed dive-and-fix approach allows for the use of the greedy and beam-search strategies, which require solving more augmentation subproblems but yield substantially better solutions than those obtained by the approach of \cite{Alfaki2014} (that uses a predetermined ordering of terminals for augmentation).

	\section{Computational results}
\label{sect:numerical-result}

In this section, we present computational results demonstrating the effectiveness and efficiency of the proposed dive-and-fix algorithms introduced in \Cref{sect:heuristic}.
In particular, we first present computational results to compare the greedy based and beam-search enhanced dive-and-fix algorithms with the direct use of the general-purpose global solver Gurobi and the two state-of-the-art algorithms of \citet{Dey2015} and \citet{Alfaki2014}.
Then, we provide further insights into the proposed algorithms by 
examining the number of \LP augmentation subproblems solved in the two proposed dive-and-fix algorithms, 
and 
the effects of applying \cref{alg:heuristic_no_sorted_mc} to evaluate the future performance of promising candidate states, 
the screening parameter $\nu$, 
and the beam width $\gamma$  on the performance of the beam-search enhanced  dive-and-fix algorithm.

We denote the greedy based dive-and-fix algorithm in \cref{alg:heuristic_no_sorted_mc} by \tbldiving and its beam-search enhanced variant in \cref{alg:beam} by \tblbeam,
both of which are implemented in {Julia 1.12.1.}
We use {\gurobi 13.0.2} to solve the \LP augmentation problems in \tbldiving and \tblbeam.
In the default setting of \tblbeam, we set $\nu=10$ and $ \gamma=5$.
All experiments were conducted on a computer equipped with an Intel Xeon Gold 6230R CPU at 2.10 GHz.

\subsection{Test sets}
\label{instances}

The testbed consists of 84 SPP instances (for which $A \cap (P \times P)=\varnothing$) and 95 GPP instances (for which $A \cap (P \times P)\neq \varnothing$).
Specifically, the SPP test set comprises
the Adhya1--4 instances {introduced by \citet{Adhya1999}},
the Bental4--5 instances {introduced by \citet{BenTal1994}},
the Foulds2--5 instances {introduced by \citet{Foulds1992}},
the Haverly1--3 instances {introduced by \citet{Haverly1978}},
the RT2 instance {introduced by \citet{Audet2000}},
the sppA0--9, sppB0--5, and sppC0--3 instances {introduced by \citet{Alfaki2013}}, 
and the randstd11--60 instances {introduced by \citet{Dey2015}}.

Following \citet{Alfaki2013Multi}, we construct 25 GPP instances in five groups: F1--5, G1--5, H1--5, I1--5, and J1--5. The numbers of sources, pools, terminals, and quality attributes are reported in \cref{table:data-scale}.
Each possible arc $(i,j) \in (S \times P)\cup (P \times P) \cup (S\times T)$ (with $i \ne j$) is included with a probability of 50\%, while the arcs in  $P \times T$ are fully preserved.
Each arc has a weight of $c_{ij}=c_i-c_j$, where $\{c_s\}_{s \in S}$ and $\{c_t\}_{t \in T}$ are chosen {independently and uniformly} from $\{0,\dots,5\}$ and $\{5,\dots,14\}$, respectively, and $\{c_p\}_{p \in P}$ are set to zero.
The node capacities $\{u_i\}_{i \in S\cup P\cup T}$ are chosen {independently and uniformly} from $\{20,\dots,59\}$, while the arc capacities $\{u_{ij}\}_{(i,j) \in A}$ are left unbounded.
The quality attributes $\{\lambda_{sk}\}_{s \in S, \, k \in K}$  at the sources are drawn {independently and uniformly} from $\{0,\dots,9\}$; the lower and upper bounds for the quality attributes at the terminals $\{\lambda_{tk}^{\min}\}_{t \in T,\, k \in K}$ and $\{\lambda_{tk}^{\max}\}_{t \in T,\, k \in K}$ are fixed at $0$ and chosen {independently and uniformly} from $\{2,\dots,6\}$, respectively. 
In addition, we construct 70 GPP instances {by extending the SPP instances} sppA0--sppA9, sppB0--5, sppC0--3, and randstd11--60, where each possible pool-to-pool arc $(i,j) \in P \times P$ with $i \ne j$ is included with probability 50\% with infinite arc capacity and zero weight, while preserving all other parameters from the original SPP instances.
We denote these 70 GPP instances as gppA0--gppA9, gppB0--5, gppC0--3, and gpp-randstd11--60.
\Cref{table:data-scale} provides a detailed description of the SPP and GPP instances, 
where column \tblnum denotes the number of instances, and
{$|A|_{\text{avg}}$, $|A|_{\min}$, and $|A|_{\max}$} denote the average, minimum, and maximum numbers of arcs, respectively.
\begin{table}[!t]
    \centering
    \small
    \caption{Statistics of the SPP and GPP instances.}
    \renewcommand{\arraystretch}{1.2}
    \label{table:data-scale}
    \begin{tabular}{lrrrrrrrr}
    \hline
    Instances & \tblnum & $|S|$ & $|P|$ & $|T|$ & $|K|$ & {$|A|_{\text{avg}}$} & {$|A|_{\min}$} & {$|A|_{\max}$} \\ \hline
    \multicolumn{9}{c}{SPP instances} \\ \hline
    Adhya1--4 & 4 & 5--8 & 2--3 & 4--5 & 4--6 & 16 & 13 & 20 \\
    Bental4--5 & 2 & 4--5 & 1--3 & 2--5 & 1--2 & 20 & 7 & 32 \\
    Foulds2--5 & 4 & 6--11 & 2--8 & 4--16 & 1 & 109 & 20 & 160 \\
    Haverly1--3 & 3 & 3 & 1 & 2 & 1 & 6 & 6 & 6 \\
    RT2 & 1 & 3 & 2 & 3 & 8 & 16 & 16 & 16 \\
    randstd11--20 & 10 & 25 & 18 & 25 & 8 & 408 & 387 & 428 \\
    randstd21--30 & 10 & 25 & 22 & 30 & 10 & 542 & 519 & 565 \\
    randstd31--40 & 10 & 30 & 22 & 35 & 10 & 649 & 626 & 671 \\
    randstd41--50 & 10 & 40 & 30 & 45 & 10 & 1136 & 1111 & 1175 \\
    randstd51--60 & 10 & 40 & 30 & 50 & 14 & 1209 & 1181 & 1230 \\
    sppA0--9 & 10 & 20 & 10 & 15 & 12 & 266 & 171 & 407 \\
    sppB0--5 & 6 & 35 & 17 & 21 & 17 & 720 & 384 & 1044 \\
    sppC0--3 & 4 & 60 & 30 & 40 & 20 & 1152 & 811 & 1451 \\
    \hline
    \multicolumn{9}{c}{GPP instances} \\ \hline
    gpp-randstd11--20 & 10 & 25 & 18 & 25 & 8 & 559 & 524 & 596 \\
    gpp-randstd21--30 & 10 & 25 & 22 & 30 & 10 & 769 & 724 & 807 \\
    gpp-randstd31--40 & 10 & 30 & 22 & 35 & 10 & 883 & 860 & 918 \\
    gpp-randstd41--50 & 10 & 40 & 30 & 45 & 10 & 1572 & 1546 & 1605 \\
    gpp-randstd51--60 & 10 & 40 & 30 & 50 & 14 & 1643 & 1585 & 1672 \\
    gppA0--9 & 10 & 20 & 10 & 15 & 12 & 311 & 216 & 450 \\
    gppB0--5 & 6 & 35 & 17 & 21 & 17 & 856 & 515 & 1169 \\
    gppC0--3 & 4 & 60 & 30 & 40 & 20 & 1577 & 1225 & 1864 \\
    F1--5 & 5 & 30 & 10 & 20 & 8 & 698 & 685 & 710 \\
    G1--5 & 5 & 40 & 11 & 30 & 9 & 1201 & 1170 & 1229 \\
    H1--5 & 5 & 50 & 12 & 40 & 11 & 1860 & 1838 & 1892 \\
    I1--5 & 5 & 60 & 13 & 50 & 14 & 2619 & 2578 & 2667 \\
    J1--5 & 5 & 70 & 14 & 60 & 17 & 3531 & 3480 & 3579 \\
    \hline
    \end{tabular}

\end{table}

\subsection{Comparison of the proposed dive-and-fix algorithms with state-of-the-art algorithms}
\label{sect:comparison-literature}

In this section, we compare the greedy based and beam-search enhanced  dive-and-fix algorithms (i.e., \tbldiving and \tblbeam) with the following three state-of-the-art approaches: 
\begin{itemize}
	\item \tblgurobi: the default branch-and-cut algorithm of Gurobi based on formulation \eqref{prob:pooling-TP0}; 
	\item \tblmin: the greedy construction heuristic of \citet{Alfaki2014};
	\item \tblgalini: the \MILP based heuristic method of \cite{Dey2015}.
\end{itemize}
Note that Gurobi is one of the state-of-the-art
global solvers and is commonly used as a benchmark to assess the performance of newly
developed algorithms.
In our experiments, we implement \tblmin in Julia, and use the code of \cite{Ceccon2022} for \tblgalini, available at \url{https://doi.org/10.5281/zenodo.4592456}.
The \NLP augmentation problems in \tblmin are also solved by Gurobi.
We report results for the benchmark methods using 
the time limits of 120 and 300 seconds. 
Following \citet{Alfaki2014}, we impose a time limit of $120/|T|$ or $300/|T|$ on each \NLP augmentation {problem} solved by \tblmin.

\cref{table:methods-spp,table:methods-gpp} summarize the computational results on SPP and GPP instances.
We report, for each instance group and method,
the average CPU time in seconds (\tbltime) and 
the average optimality gap (\tblgap).
The optimality gap (with respect to the best available lower bound) is defined as 
$$\frac{o-\tblbound}{|\tblbound|} \times 100\%, $$ 
where \tblbound denotes optimal value or {the best available lower bound} of the pooling problem
obtained by using Gurobi to solve formulation \eqref{prob:pooling-TP0} with a time limit of 7200 seconds, 
and $o \in \{o_{\tblgurobi}, o_{\tblmin}, o_{\tblgalini}, o_{\tbldiving}, o_{\tblbeam}\}$ denotes the objective value of the solution returned by the methods.
The optimality gap quantifies the quality of the solutions: the smaller  the optimality gap, the better the solution.

\subsubsection{Results on benchmark SPP instances}

\begin{table}[!t]
    \centering
    \small
    \caption{Comparison of \tblgurobi, \tblmin, \tblgalini, \tbldiving, and \tblbeam on the SPP instances.}
    \renewcommand{\arraystretch}{1.2}
    \label{table:methods-spp}
    \begin{tabular}{lrrrrrrrrrrr}
    \hline
    \multirow{2}{*}{Instances} & \multirow{2}{*}{\tblnum} & \multicolumn{2}{c}{\tblgurobi} & \multicolumn{2}{c}{\tblmin} & \multicolumn{2}{c}{\tblgalini} & \multicolumn{2}{c}{\tbldiving} & \multicolumn{2}{c}{\tblbeam} \\
    \cmidrule(r){3-4} \cmidrule(r){5-6} \cmidrule(r){7-8} \cmidrule(r){9-10} \cmidrule(r){11-12}
     &  & \tbltime & \tblgap & \tbltime & \tblgap & \tbltime & \tblgap & \tbltime & \tblgap & \tbltime & \tblgap \\ \hline
    \multicolumn{12}{c}{120 seconds} \\ \hline
    Adhya1-4 & 4 & 2.0 & 0.0 & 0.1 & 1.1 & 0.2 & 4.4 & $<0.1$ & 4.0 & $<0.1$ & 4.0 \\
    Bental4-5 & 2 & 1.7 & 0.0 & $<0.1$ & 0.0 & 0.1 & 0.0 & $<0.1$ & 0.0 & $<0.1$ & 0.0 \\
    Foulds2-5 & 4 & 1.9 & 0.0 & 0.7 & 9.4 & 90.2 & 38.4 & 0.2 & 0.0 & 1.9 & 0.0 \\
    Haverly1-3 & 3 & 1.8 & 0.0 & $<0.1$ & 0.0 & 0.1 & 0.0 & $<0.1$ & 0.0 & $<0.1$ & 0.0 \\
    RT2 & 1 & 1.2 & 0.0 & $<0.1$ & 0.0 & 0.1 & 0.0 & $<0.1$ & 0.0 & $<0.1$ & 0.0 \\
    randstd11-20 & 10 & 120.0 & 3.6 & 5.8 & 42.8 & 94.4 & 3.8 & 0.1 & 24.3 & 6.9 & 9.3 \\
    randstd21-30 & 10 & 109.9 & 13.5 & 7.1 & 36.8 & 101.1 & 2.6 & 0.2 & 20.7 & 15.0 & 5.3 \\
    randstd31-40 & 10 & 120.0 & 12.5 & 17.5 & 45.1 & 120.0 & 7.2 & 0.3 & 24.0 & 19.5 & 9.3 \\
    randstd41-50 & 10 & 120.0 & 46.7 & 26.4 & 48.5 & 120.0 & 36.7 & 0.5 & 29.2 & 41.3 & 11.4 \\
    randstd51-60 & 10 & 120.0 & 81.2 & 23.0 & 50.9 & 118.2 & 23.2 & 0.6 & 24.2 & 46.7 & 8.9 \\
    sppA0-9 & 10 & 110.4 & 0.9 & 2.2 & 31.6 & 53.6 & 2.3 & 0.1 & 31.1 & 1.9 & 11.7 \\
    sppB0-5 & 6 & 120.0 & 10.7 & 31.4 & 37.6 & 120.0 & 4.1 & 0.3 & 28.5 & 11.9 & 15.6 \\
    sppC0-3 & 4 & 120.0 & 88.9 & 19.5 & 52.5 & 120.0 & 58.7 & 0.6 & 39.7 & 48.3 & 28.5 \\
    \hline
    All & 84 & 99.2 & 23.9 & 13.0 & 36.1 & 91.5 & 14.1 & 0.3 & 22.4 & 18.9 & 9.3 \\
    \hline
    \multicolumn{12}{c}{300 seconds} \\ \hline
    Adhya1-4 & 4 & 1.8 & 0.0 & 0.1 & 1.1 & 0.2 & 4.4 & $<0.1$ & 4.0 & $<0.1$ & 4.0 \\
    Bental4-5 & 2 & 2.1 & 0.0 & $<0.1$ & 0.0 & 0.1 & 0.0 & $<0.1$ & 0.0 & $<0.1$ & 0.0 \\
    Foulds2-5 & 4 & 2.6 & 0.0 & 0.7 & 9.4 & 225.1 & 38.0 & 0.2 & 0.0 & 1.9 & 0.0 \\
    Haverly1-3 & 3 & 1.9 & 0.0 & $<0.1$ & 0.0 & $<0.1$ & 0.0 & $<0.1$ & 0.0 & $<0.1$ & 0.0 \\
    RT2 & 1 & 1.7 & 0.0 & $<0.1$ & 0.0 & $<0.1$ & 0.0 & $<0.1$ & 0.0 & $<0.1$ & 0.0 \\
    randstd11-20 & 10 & 300.0 & 3.0 & 5.6 & 42.8 & 193.4 & 3.2 & 0.1 & 24.3 & 6.9 & 9.3 \\
    randstd21-30 & 10 & 248.6 & 7.0 & 7.5 & 36.8 & 174.1 & 2.0 & 0.2 & 20.7 & 15.0 & 5.3 \\
    randstd31-40 & 10 & 300.0 & 10.3 & 18.8 & 45.3 & 263.8 & 3.7 & 0.3 & 24.0 & 19.5 & 9.3 \\
    randstd41-50 & 10 & 300.0 & 27.5 & 36.1 & 48.5 & 300.0 & 32.4 & 0.5 & 29.2 & 41.3 & 11.4 \\
    randstd51-60 & 10 & 300.0 & 45.1 & 23.2 & 50.9 & 278.4 & 7.8 & 0.6 & 24.2 & 46.7 & 8.9 \\
    sppA0-9 & 10 & 272.5 & 0.8 & 2.2 & 31.6 & 125.7 & 2.1 & 0.1 & 31.1 & 1.9 & 11.7 \\
    sppB0-5 & 6 & 300.0 & 7.1 & 64.6 & 37.6 & 260.6 & 3.3 & 0.3 & 28.5 & 11.9 & 15.6 \\
    sppC0-3 & 4 & 300.0 & 77.6 & 19.6 & 52.5 & 300.0 & 33.2 & 0.6 & 39.7 & 48.3 & 28.5 \\
    \hline
    All & 84 & 242.2 & 15.4 & 16.7 & 36.1 & 203.0 & 9.9 & 0.3 & 22.4 & 18.9 & 9.3 \\
    \hline
    \end{tabular}
\end{table}

We first observe from \cref{table:methods-spp} that \tbldiving is substantially  more efficient than   \tblgurobi, \tblmin, and \tblgalini.
Specifically, \tbldiving returns an average CPU time of 0.3 seconds, 
whereas under a 120-second time limit, \tblgurobi, \tblmin, and \tblgalini return average CPU times of 99.2, 13.0, and 91.5 seconds, respectively, and under a 300-second time limit, \tblgurobi, \tblmin, and \tblgalini return average CPU times of
242.2, 16.7, and 203.0 seconds, respectively.
The computational efficiency of \tbldiving is mainly attributed to the {fact} that \tbldiving only requires solving a smaller number of \LP augmentation subproblems of the form \eqref{prob:pooling-TP-augmenting-LP} (as shown in \cref{subsub:complexity}), which are polynomial-time solvable.
In contrast, \tblmin requires solving nonconvex \NLP augmentation subproblems,
and \tblgurobi and \tblgalini ~ {involve} potentially time-consuming branch-and-bound procedures to solve nonconvex NLP and MILP problems, respectively.
Despite its computational efficiency, \tbldiving is generally less competitive in terms of solution quality, especially under the 300-second time limit; see column \tblgap.
Indeed, \tbldiving yields an average optimality gap of 22.4\%, which is lower than 36.1\% obtained by \tblmin but higher than 15.4\% and 9.9\% obtained by \tblgurobi and \tblgalini, respectively.

\begin{figure}[t]
    \centering
    \begin{subfigure}[b]{0.47\textwidth}
        \centering
        \includegraphics[width=\textwidth]
        {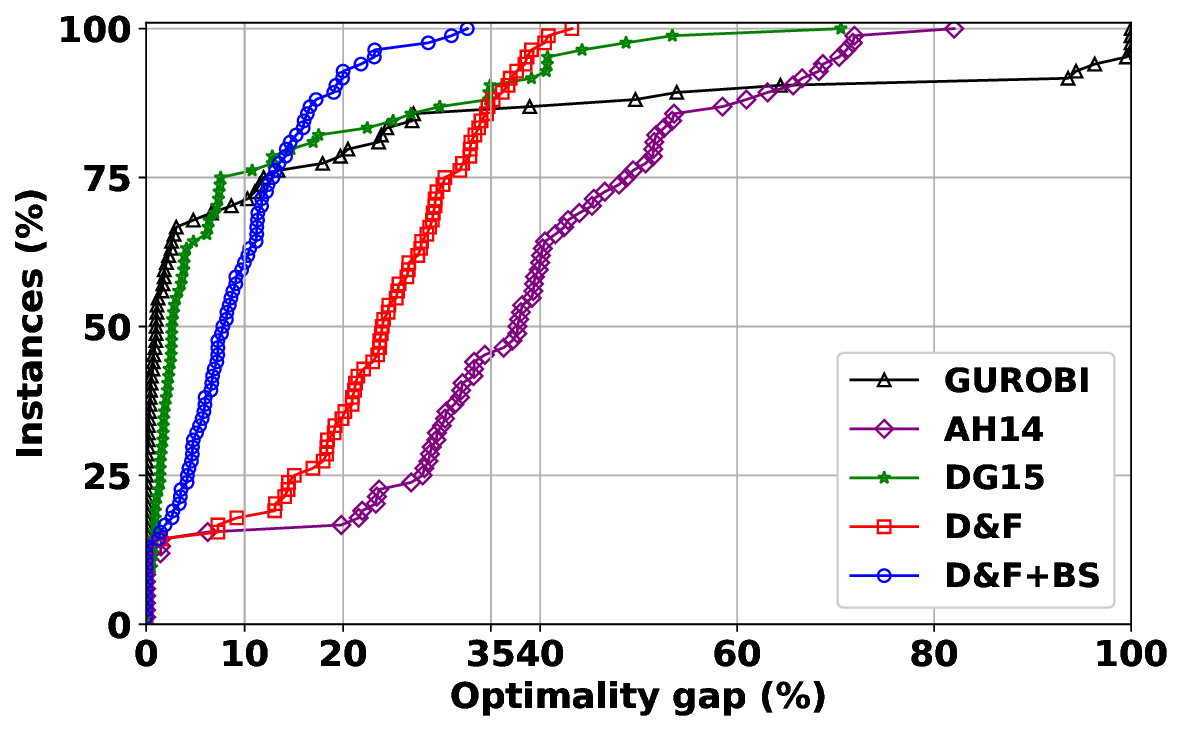}
        \caption{}
        \label{fig:spp-300-gap}
    \end{subfigure}
    \hfill
    \begin{subfigure}[b]{0.47\textwidth}
        \centering
        \includegraphics[width=\textwidth]
        {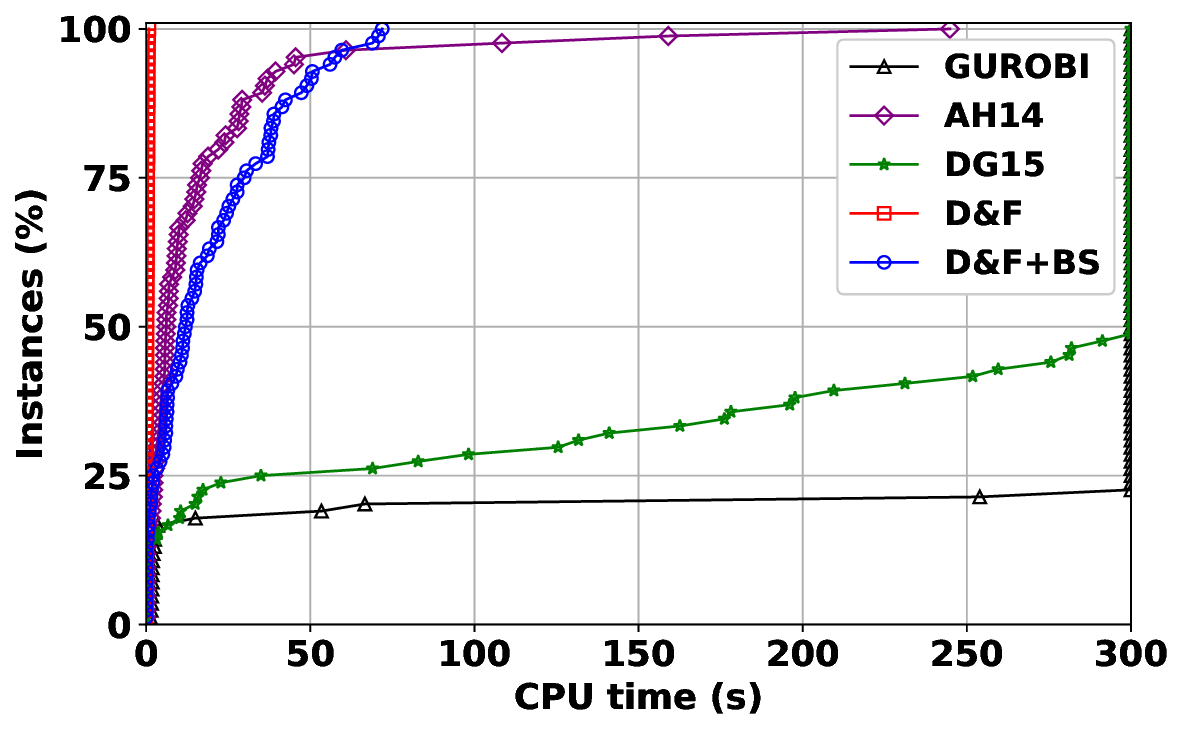}
        \caption{}
        \label{fig:spp-300-time}
    \end{subfigure}
    \caption{Performance profiles of (a) the optimality gap and (b) CPU time for \tblgurobi, \tblmin, \tblgalini, \tbldiving, and \tblbeam on SPP instances under a 300-second time limit.}
    \label{fig:methods-spp-300}
\end{figure}

Using the beam-search strategy in \cref{subsect:beam-rollout-fast-cross}, we can mitigate the limitation of \tbldiving in finding high-quality solutions.
Indeed, as shown in  \cref{table:methods-spp}, equipped with the beam-search strategy,  \tblbeam achieves an average optimality gap of {9.3}\%, which is much smaller than $22.4\%$ returned by \tbldiving.
In addition, \tblbeam overall outperforms all three state-of-the-art  approaches.
In particular, under the 120-second time limit,  the average optimality gaps returned by \tblgurobi, \tblmin, and \tblgalini are 23.9\%, 36.1\%, and 14.1\%, respectively, and 
under the 300-second time limit, 
the average gaps returned by \tblgurobi, \tblmin, and \tblgalini are 15.4\%, 36.1\%, and 9.9\%, respectively.
{Note that for \tblbeam and \tbldiving, the optimality gaps under 120-second and 300-second time limits are identical as  \tblbeam and \tbldiving can solve all instances within 120 seconds; see \cref{fig:spp-300-time}.}
From \cref{table:methods-spp}, we also observe that the computational overhead incurred by the beam-search strategy is not large.
Overall, the average CPU time returned by \tblbeam is 18.9 seconds, which is much smaller than those returned by \tblgurobi and \tblgalini.

The computational advantage of the proposed  \tbldiving and \tblbeam is intuitively depicted in \cref{fig:spp-300-gap,fig:spp-300-time}, where we plot the performance profiles of the optimality gaps and the CPU times returned by the five methods under a time limit of 300 seconds.
From \cref{fig:spp-300-gap}, we observe that the proposed \tbldiving and \tblbeam outperform \tblmin in terms {of} solution quality.
Although \tblgurobi and \tblgalini produce solutions with optimality gaps of at most 10\% for a larger proportion of instances than \tblbeam, the proposed \tblbeam exhibits greater robustness.
Indeed, for all instances, \tblbeam can return an optimality gap below 35\%,
{whereas}, for about 10\% {of the} instances, \tblgurobi and \tblgalini return optimality gaps exceeding 35\%.
{Regarding} the solution efficiency of the five methods, we observe from {\cref{fig:spp-300-time}} {that} \tbldiving, \tblbeam, and \tblmin are much more {computationally} efficient than \tblgurobi and \tblgalini. 
Indeed, for a fairly large number of instances, \tblgurobi and \tblgalini hit the 300-second time limit, while \tbldiving and \tblbeam can solve all instances within 100 seconds and \tblmin can solve all instances within 300 seconds.
Comparing the computational efficiency of \tbldiving, \tblbeam, and \tblmin, we observe that \tbldiving performs {best}, followed by {\tblmin and \tblbeam}.

\subsubsection{Results on large-scale GPP instances}

\begin{table}[!t]
    \centering
    \small
    \caption{Comparison of \tblgurobi, \tblmin, \tbldiving, and \tblbeam on the GPP instances.}
    \renewcommand{\arraystretch}{1.2}
    \label{table:methods-gpp}
    \begin{tabular}{lrrrrrrrrr}
    \hline
    \multirow{2}{*}{Instances} & \multirow{2}{*}{\tblnum} & \multicolumn{2}{c}{\tblgurobi} & \multicolumn{2}{c}{\tblmin} & \multicolumn{2}{c}{\tbldiving} & \multicolumn{2}{c}{\tblbeam} \\
    \cmidrule(r){3-4} \cmidrule(r){5-6} \cmidrule(r){7-8} \cmidrule(r){9-10}
     &  & \tbltime & \tblgap & \tbltime & \tblgap & \tbltime & \tblgap & \tbltime & \tblgap \\ \hline
    \multicolumn{10}{c}{120 seconds} \\ \hline
    F1-5 & 5 & 120.0 & 8.8 & 64.8 & 47.0 & 0.1 & 23.6 & 2.1 & 8.9 \\
    G1-5 & 5 & 120.0 & 21.3 & 95.2 & 60.5 & 0.4 & 35.2 & 14.3 & 14.7 \\
    H1-5 & 5 & 120.0 & 91.5 & 119.4 & 77.6 & 0.5 & 37.1 & 12.1 & 17.6 \\
    I1-5 & 5 & 120.0 & 100.0 & 120.0 & 100.0 & 0.7 & 39.9 & 15.0 & 13.7 \\
    J1-5 & 5 & 120.0 & 100.0 & 120.0 & 100.0 & 1.0 & 28.9 & 2.1 & 7.9 \\
    gpp-randstd11-20 & 10 & 120.0 & 43.3 & 104.9 & 52.7 & 0.3 & 41.8 & 6.0 & 24.0 \\
    gpp-randstd21-30 & 10 & 120.0 & 100.0 & 119.1 & 82.1 & 0.6 & 40.3 & 13.4 & 23.7 \\
    gpp-randstd31-40 & 10 & 120.0 & 100.0 & 117.0 & 92.3 & 0.7 & 45.5 & 18.9 & 28.8 \\
    gpp-randstd41-50 & 10 & 120.0 & 100.0 & 120.0 & 100.0 & 2.6 & 55.2 & 43.9 & 41.7 \\
    gpp-randstd51-60 & 10 & 120.0 & 100.0 & 120.0 & 100.0 & 2.1 & 55.4 & 49.4 & 37.9 \\
    gppA0-9 & 10 & 120.0 & 54.7 & 61.7 & 37.5 & 0.1 & 41.2 & 1.8 & 22.7 \\
    gppB0-5 & 6 & 120.0 & 73.0 & 118.7 & 58.5 & 0.5 & 43.9 & 12.0 & 23.9 \\
    gppC0-3 & 4 & 120.0 & 100.0 & 120.0 & 100.0 & 2.1 & 64.2 & 51.2 & 47.1 \\
    \hline
    All & 95 & 120.0 & 78.2 & 107.6 & 77.1 & 0.9 & 43.6 & 19.4 & 25.6 \\
    \hline
    \multicolumn{10}{c}{300 seconds} \\ \hline
    F1-5 & 5 & 300.0 & 0.5 & 176.8 & 42.7 & 0.1 & 23.6 & 2.1 & 8.9 \\
    G1-5 & 5 & 300.0 & 21.2 & 273.0 & 53.3 & 0.4 & 35.2 & 14.3 & 14.7 \\
    H1-5 & 5 & 300.0 & 39.6 & 281.5 & 49.2 & 0.5 & 37.1 & 12.1 & 17.6 \\
    I1-5 & 5 & 300.0 & 88.2 & 300.0 & 58.5 & 0.7 & 39.9 & 15.0 & 13.7 \\
    J1-5 & 5 & 300.0 & 100.0 & 286.3 & 95.0 & 1.0 & 28.9 & 2.1 & 7.9 \\
    gpp-randstd11-20 & 10 & 300.0 & 22.6 & 234.9 & 56.5 & 0.3 & 41.8 & 6.0 & 24.0 \\
    gpp-randstd21-30 & 10 & 300.0 & 100.0 & 241.4 & 52.0 & 0.6 & 40.3 & 13.4 & 23.7 \\
    gpp-randstd31-40 & 10 & 300.0 & 100.0 & 258.9 & 56.4 & 0.7 & 45.5 & 18.9 & 28.8 \\
    gpp-randstd41-50 & 10 & 300.0 & 100.0 & 300.0 & 99.7 & 2.6 & 55.2 & 43.9 & 41.7 \\
    gpp-randstd51-60 & 10 & 300.0 & 100.0 & 290.9 & 99.2 & 2.1 & 55.4 & 49.4 & 37.9 \\
    gppA0-9 & 10 & 300.0 & 23.1 & 106.2 & 34.8 & 0.1 & 41.2 & 1.8 & 22.7 \\
    gppB0-5 & 6 & 300.0 & 59.1 & 264.3 & 51.0 & 0.5 & 43.9 & 12.0 & 23.9 \\
    gppC0-3 & 4 & 300.0 & 100.0 & 300.0 & 100.0 & 2.1 & 64.2 & 51.2 & 47.1 \\
    \hline
    All & 95 & 300.0 & 68.0 & 249.5 & 65.1 & 0.9 & 43.6 & 19.4 & 25.6 \\
    \hline
    \end{tabular}
\end{table}

\begin{figure}[t]
    \centering
    \begin{subfigure}[b]{0.45\textwidth}
        \centering
        \includegraphics[width=\textwidth]
        {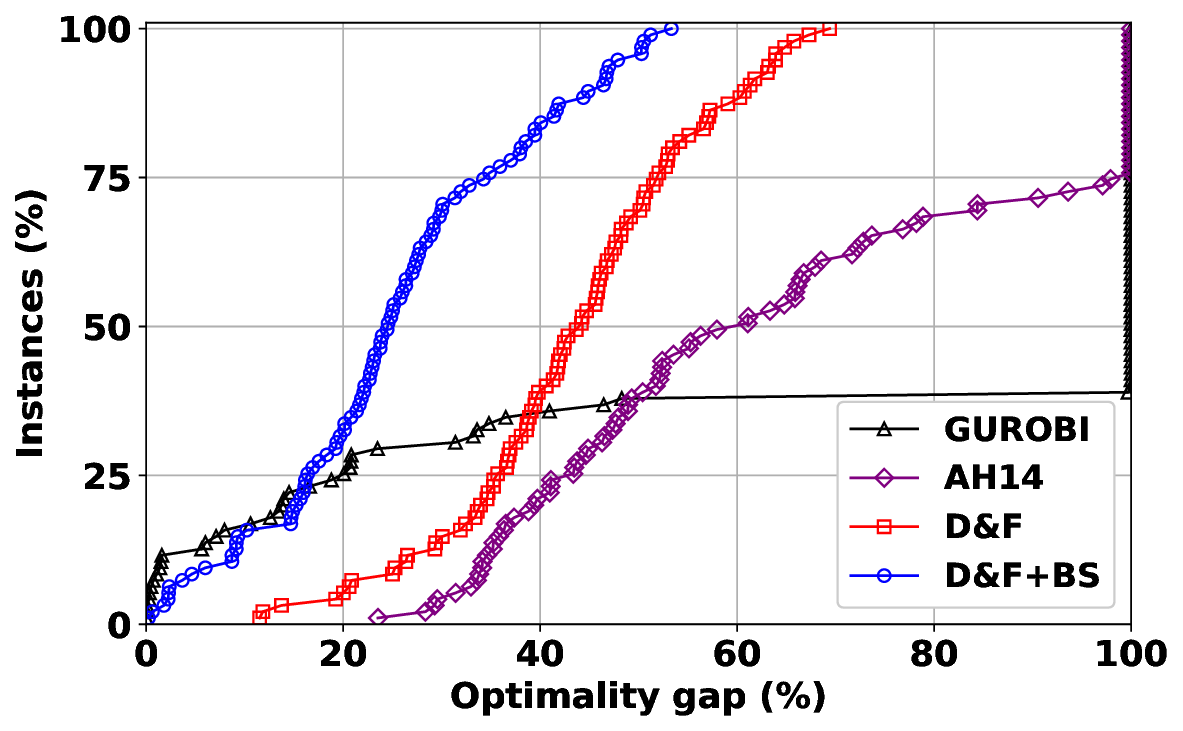}
        \caption{}
        \label{fig:gpp-300-gap}
    \end{subfigure}
    \hfill
    \begin{subfigure}[b]{0.45\textwidth}
        \centering
        \includegraphics[width=\textwidth]
        {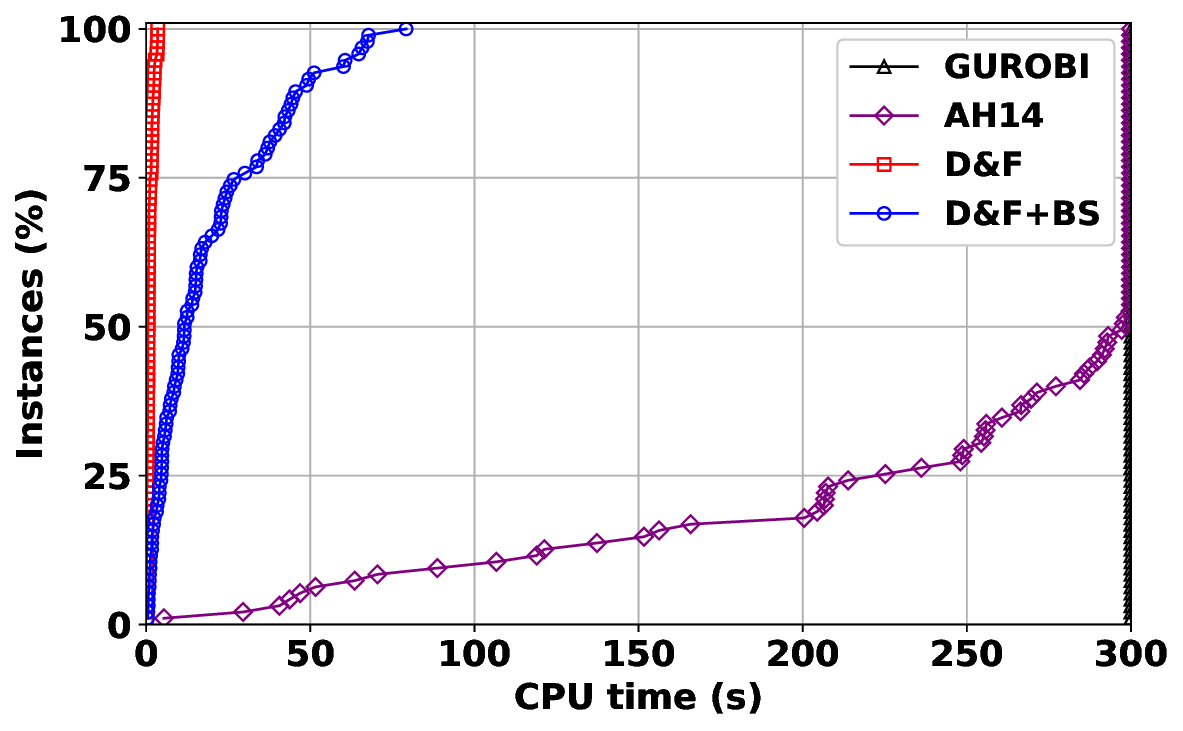}
        \caption{}
        \label{fig:gpp-300-time}
    \end{subfigure}
    \caption{Performance profiles of (a) the optimality gap and (b) CPU time for \tblgurobi, \tblmin, \tbldiving, and \tblbeam on GPP instances under a 300-second time limit.}
    \label{fig:methods-gpp-300}
\end{figure}

Next, we compare the performance of \tblgurobi, \tblmin, \tbldiving, and \tblbeam on  GPP instances in \cref{table:methods-gpp}.
We do not report the results for \tblgalini on the GPP instances because the code of \cite{Ceccon2022} can only tackle SPP instances.
From \Cref{table:methods-gpp}, we first observe  that compared with SPP instances,  \tblgurobi and \tblmin perform much worse on GPP instances.
In particular, none of the instances can be solved by \tblgurobi within the 300-second time limit and the CPU times returned by \tblmin are very large.
As for the solution quality, even under a 300-second time limit, the average optimality gaps returned by \tblgurobi and \tblmin remain as high as
68.0\% and 65.1\%, respectively.
Indeed, for some GPP instances, we observe that the average optimality gaps returned by \tblgurobi and \tblmin are 100\%, implying that \tblgurobi and \tblmin  can only detect the all-zero trivial solutions with an objective value of 0 for such instances.
In sharp contrast, the proposed \tblbeam is still very robust  on GPP instances. 
Overall,  \tblbeam achieves an average optimality gap of 25.6\% with
an average CPU time of 19.4 seconds.
The advantage of the proposed \tblbeam over  \tblgurobi and \tblmin on GPP instances is further intuitively depicted in \cref{fig:gpp-300-gap,fig:gpp-300-time} where we observe that the blue-circle curve corresponding to \tblbeam is generally much higher than the black-triangle and purple-diamond curves corresponding to \tblgurobi and \tblmin.
In addition, {similar to that for the SPP instances}, the beam-search strategy {described in \cref{subsect:beam-rollout-fast-cross} is also highly effective on the GPP instances, substantially improving} the ability of the proposed dive-and-fix {algorithm to find} high-quality solutions.
Indeed, {incorporating} the beam-search strategy {reduces} the average optimality gap from 43.6\% (returned by \tbldiving) to 25.6\% (returned by \tblbeam), {without incurring substantial computational overhead}.

In summary, our computational results demonstrate the effectiveness and efficiency of the proposed dive-and-fix approaches for solving the pooling problems over the three state-of-the-art approaches  \tblgurobi, \tblmin, and \tblgalini (for the SPP).
In particular, compared with   \tblgurobi, \tblmin, and \tblgalini,
 (i) the proposed \tbldiving is substantially more computationally efficient and (ii) the proposed \tblbeam, {which incorporates} the beam-search strategy in \cref{subsect:beam-rollout-fast-cross}, is more robust in finding high-quality solutions while maintaining high computational efficiency.

\subsection{More insights into the proposed dive-and-fix algorithms}
\label{sect:compare-config}

In this subsection, we report computational results to provide further insights into the proposed greedy and beam-search enhanced dive-and-fix algorithms.

\subsubsection{Number of solved \LP problems}
\label{subs:reduce}

\begin{figure}[t]
    \centering
    \includegraphics[width=0.45\textwidth]
    {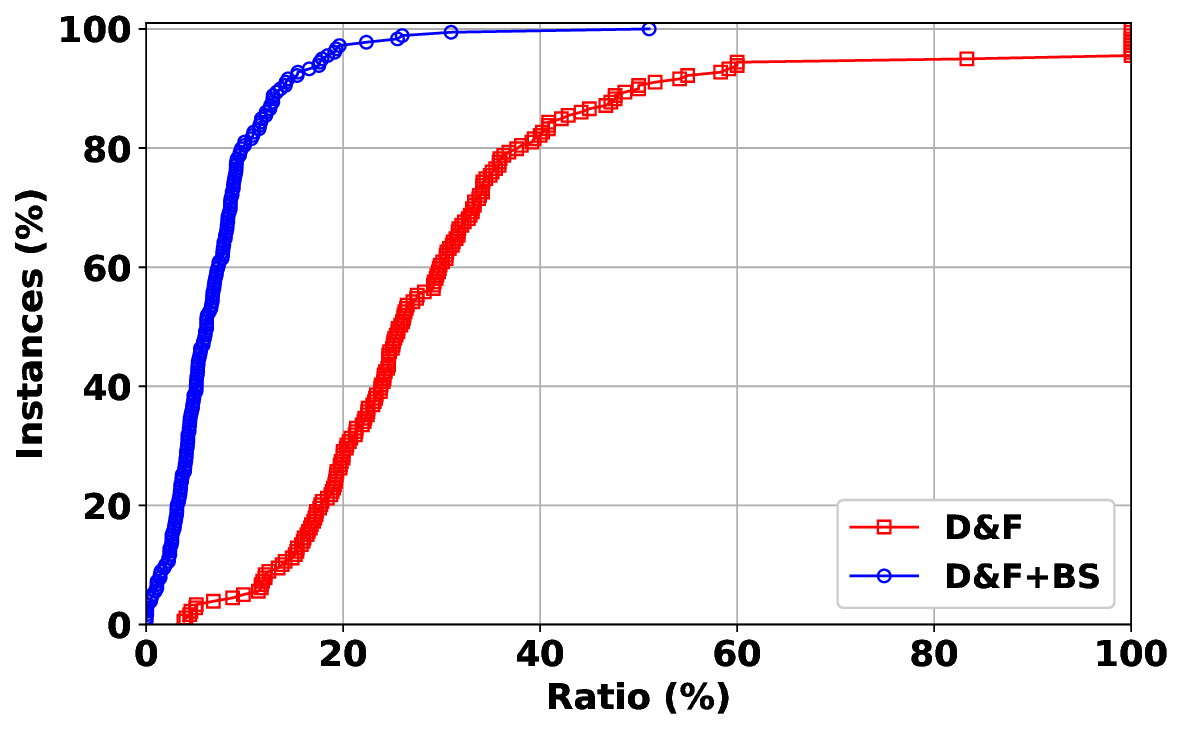}
    \caption{Performance profiles of the ratios of the numbers of \LP subproblems actually solved by
    \cref{alg:heuristic_no_sorted_mc,alg:beam}
    to their corresponding worst-case upper bounds on both SPP and GPP instances.}
    \label{fig:lp}
\end{figure}

To gain further insight into the computational efficiency of the proposed dive-and-fix algorithms,
we report
{the ratios of the numbers of \LP subproblems actually solved by
	\cref{alg:heuristic_no_sorted_mc,alg:beam}
	to their corresponding worst-case upper bounds (denoted as $\text{R}_{\LP}$):}
\begin{equation}
	\label{eq:lp-reduction-ratio}
	\frac{\text{\# solved LP}}{\text{MaxLP}_a}
	\times 100\%,
\end{equation}
where {$a=1$ and $a=2$ correspond to \tbldiving and \tblbeam, respectively, and
	$\text{MaxLP}_1$ and $\text{MaxLP}_2$, defined in
	\eqref{Maxiter1} and \eqref{Maxiter2}, are the corresponding worst-case upper bounds on the numbers of \LP subproblems solved by the two algorithms.}
\cref{fig:lp} plots the performance profiles of $\text{R}_{\LP}$ values on SPP and GPP instances.
We observe that {the $\text{R}_{\LP}$ values returned by both \tbldiving and \tblbeam are generally small, indicating that the actual numbers of \LP subproblems solved by these algorithms are substantially smaller than their corresponding worst-case upper bounds.}
In particular, the $\text{R}_{\LP}$ values returned by  \tbldiving and \tblbeam are less than $40\%$ on more than $80\%$ and $99\%$ of the instances, respectively.
These results can be attributed to the use of
\cref{prob:minkbob}
in \cref{alg:heuristic_no_sorted_mc,alg:beam},
which allows \tbldiving and \tblbeam to {eliminate terminals that cannot yield an improvement over the current solution, thereby avoiding a large number of unnecessary \LP solves.}

\subsubsection{Effect of applying \cref{alg:heuristic_no_sorted_mc} to filter promising states in \cref{alg:beam}}
\label{subsub:}

To further evaluate the effect of using \cref{alg:heuristic_no_sorted_mc} to filter promising states in \cref{alg:beam},
we compare \tblbeam with a variant of \cref{alg:beam}, 
denoted by \tblbasic, in which
steps 11--18 of \cref{alg:beam} are replaced by 
$$
\mathcal{D} \leftarrow \bigcup_{b\in\mathcal{B}}
\left\{ \left[ C_b\cup\{\tau\}, T_b\setminus\{\tau\}, \left( \tilde{x}^{C_b\cup\{\tau\}}, \tilde{y}^{C_b\cup\{\tau\}} \right) \right] : \tau\in T_b \right\}.
$$
Note that in step 19 of this variant, $\mathcal{B}$ is updated to include
$\min\{\gamma,|\mathcal{D}|\}$ states in $\mathcal{D}$ with the smallest values of $\tilde{o}_b^\tau$.
Thus, at each iteration of \tblbasic, 
\tblbasic also retains up to $\gamma$ promising candidate states based solely on the objective values of the corresponding augmentation subproblems \eqref{prob:pooling-TP-augmenting-LP}.

\begin{figure}[t]
    \centering
    \begin{subfigure}[b]{0.45\textwidth}
        \centering
        \includegraphics[width=\textwidth]{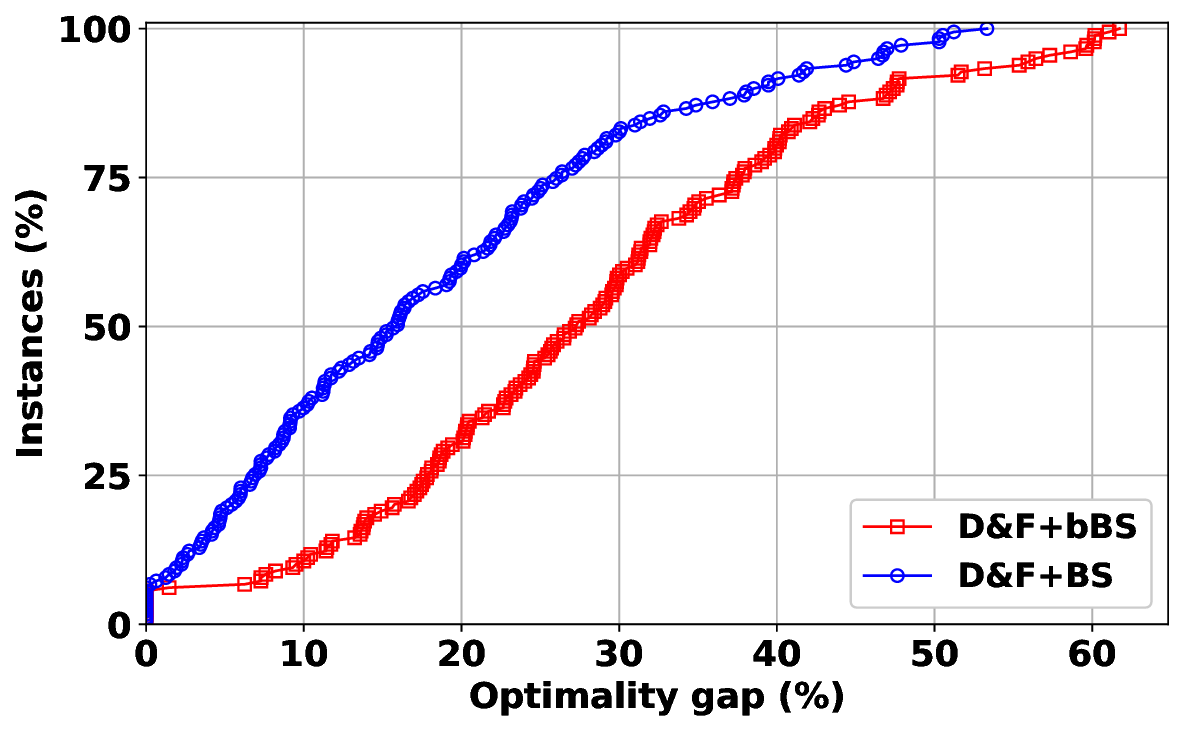}
        \caption{}
        \label{fig:compare-beam-search-gap}
    \end{subfigure}
    \hfill
    \begin{subfigure}[b]{0.45\textwidth}
        \centering
        \includegraphics[width=\textwidth]{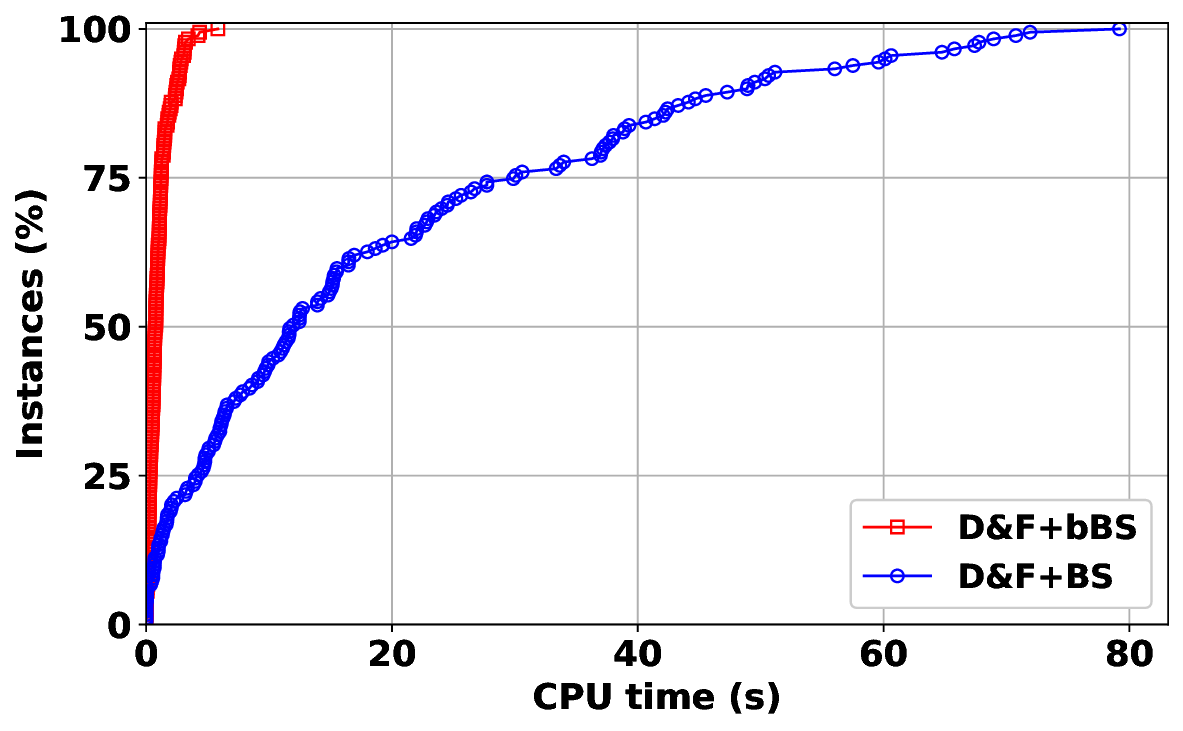}
        \caption{}
        \label{fig:compare-beam-search-time}
    \end{subfigure}
    \caption{Performance profiles of (a) the optimality gap and (b) CPU time for \tblbasic and \tblbeam on both SPP and GPP instances.}
    \label{fig:compare-beam-search}
\end{figure}

\Cref{fig:compare-beam-search} presents the performance profiles of the optimality gaps and CPU times of \tblbeam and \tblbasic on SPP and GPP instances.
We first observe that applying \cref{alg:heuristic_no_sorted_mc} to evaluate the future effects of candidate states can lead to a relatively large increase of the CPU time. 
Overall, \tblbasic terminates within 5 seconds for all instances
whereas \tblbeam returns a CPU time of more than 30 seconds for about 25\% of instances (although it can still terminate within about 80 seconds for all instances).
However, the use of \cref{alg:heuristic_no_sorted_mc} to filter promising states in \cref{alg:beam} can also
substantially enhance the capability of the dive-and-fix approach in finding a high-quality solution for the pooling problem.
This is evident from \Cref{fig:compare-beam-search-gap}, where the blue-circular curve corresponding to \tblbeam generally lies much higher than the red-square curve corresponding to \tblbasic.

\subsubsection{Effect of the screening parameter $\nu$ and the beam width $\gamma$ in \tblbeam}

\begin{figure}[t]
    \centering
    \begin{subfigure}[b]{0.45\textwidth}
        \centering
        \includegraphics[width=\textwidth]{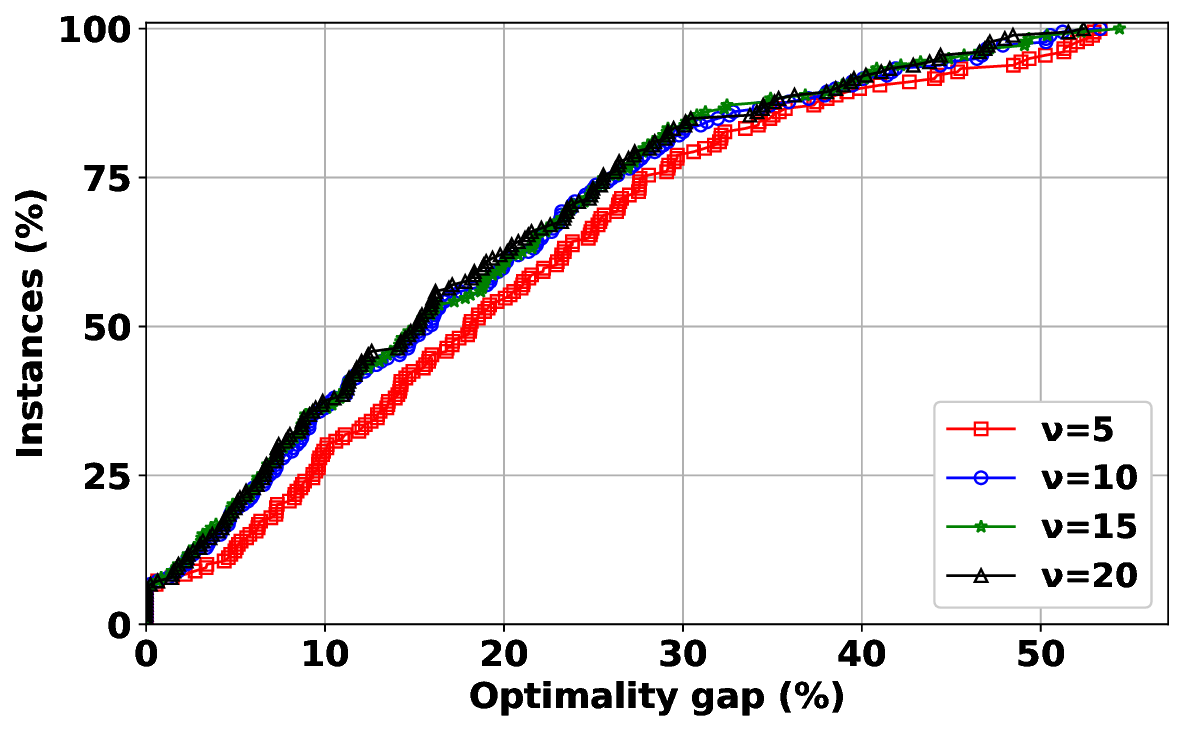}
        \caption{}
        \label{fig:compare-k-gap}
    \end{subfigure}
    \hfill
    \begin{subfigure}[b]{0.45\textwidth}
        \centering
        \includegraphics[width=\textwidth]{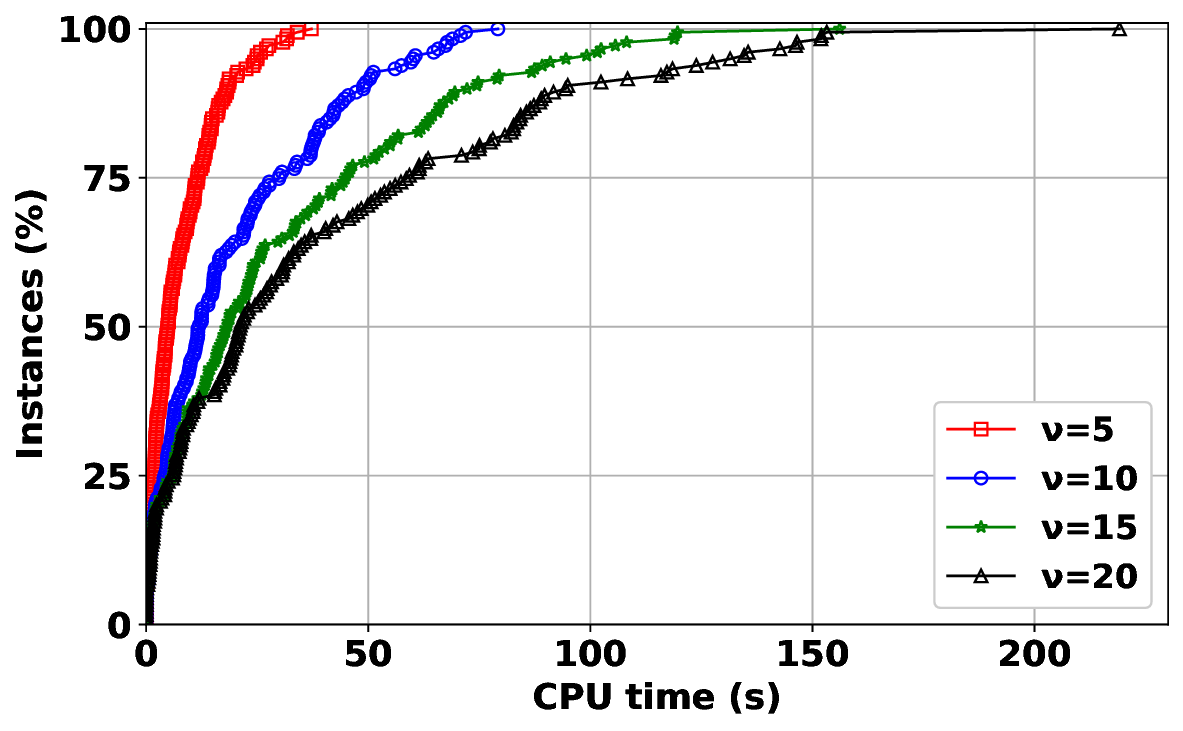}
        \caption{}
        \label{fig:compare-k-time}
    \end{subfigure}
    \caption{Performance profiles of (a) the optimality gap and (b) CPU time for \tblbeam with $\nu\in\{5,10,15,20\}$ and $\gamma=5$ on both SPP and GPP instances.}
    \label{fig:compare-k}
\end{figure}

In \tblbeam,  the screening parameter $\nu$ determines the maximum number of promising candidate states retained for each current beam state before applying \cref{alg:heuristic_no_sorted_mc}, whereas the beam width parameter $\gamma$ determines the number of states considered in each iteration. 
These two parameters control the trade-off between solution quality and computational efficiency: larger values of $\nu$ and $\gamma$ generally yield higher-quality solutions, but at the cost of reduced computational efficiency.
In the default setting, we set  the screening parameter $\nu=10$  and  the beam width $\gamma=5$.
Here, we further investigate the performance effect of these two parameters.
We first compare the performance of \tblbeam with $\gamma=5$ and different values of the screening parameter $\nu \in \{5,10,15,20\}$. 
\Cref{fig:compare-k} plots the performance profiles of the optimality gap and CPU time on both SPP and GPP instances.
From \Cref{fig:compare-k-gap}, we observe that increasing $\nu$ from 5 to 10 can effectively improve solution quality.
This is quite expected because a larger $\nu$ allows more promising candidate states to be evaluated. 
However, when increasing $\nu$ from $10$ to $15$ or $20$, the additional improvement is negligible.
In contrast, we observe from \Cref{fig:compare-k-time} that increasing $\nu$ from $10$ to $15$ or $20$ leads to a fairly large increase of the CPU time.
Due to this, we set $\nu=10$ as the default screening parameter in the proposed \tblbeam.

\begin{figure}[t]
    \centering
    \begin{subfigure}[b]{0.45\textwidth}
        \centering
        \includegraphics[width=\textwidth]{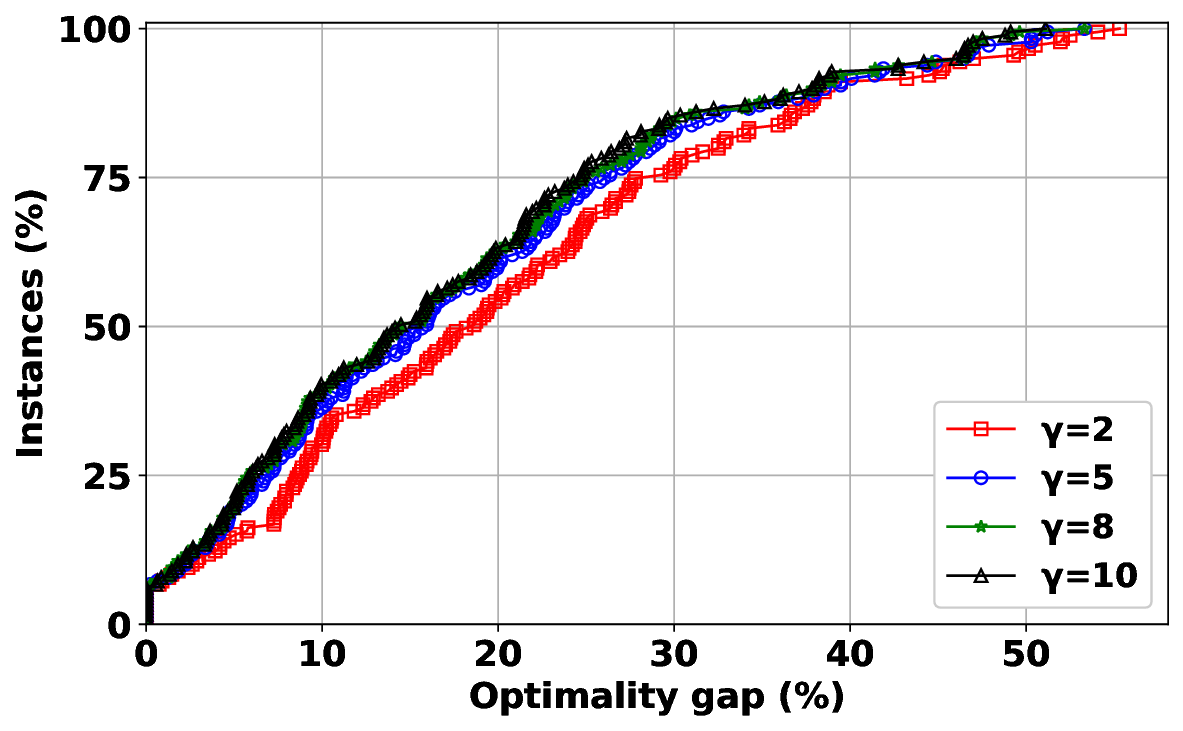}
        \caption{}
        \label{fig:compare-w-gap}
    \end{subfigure}
    \hfill
    \begin{subfigure}[b]{0.45\textwidth}
        \centering
        \includegraphics[width=\textwidth]{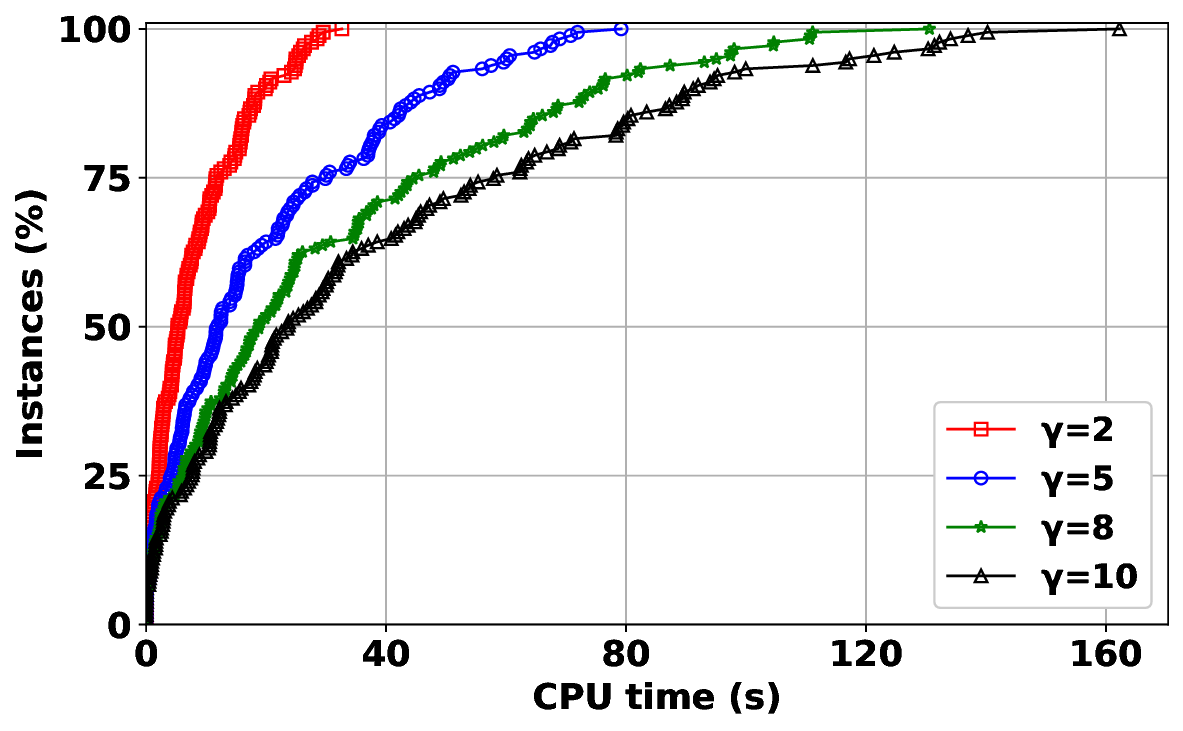}
        \caption{}
        \label{fig:compare-w-time}
    \end{subfigure}
    \caption{Performance profiles of (a) the optimality gap and (b) CPU time for \tblbeam with $\gamma\in\{2,5,8,10\}$ and $\nu=10$ on both SPP and GPP instances.}
    \label{fig:compare-w}
\end{figure}

Next, we compare the performance of \tblbeam with $\nu=10$  and different beam widths  $\gamma\in\{2,5,8,10\}$.
The computational results on both the SPP and GPP instances are summarized in \Cref{fig:compare-w}.
From \Cref{fig:compare-w-gap}, we observe that increasing $\gamma$ from 2 to 5 can effectively improve solution quality, whereas further increases yield only limited additional improvement.
As for computational efficiency, \Cref{fig:compare-w-time} shows that the computational cost increases with the increase of $\gamma$.
Due to this, we set $\gamma=5$ as the default beam width in the proposed \tblbeam.

	\section{Conclusion}
\label{subsec:conclusion}

In this paper, we have revisited the TP formulation of the pooling problem and derived an equivalent formulation involving only routing variables, thereby making it more amenable to algorithmic design.
In particular, we have shown that augmenting an existing feasible solution by incorporating an additional terminal can be formulated as an \LP problem.
This useful insight has led us to develop a dive-and-fix framework that starts from the all-zero trivial solution and sequentially augments and fixes the flow associated with one terminal at a time. 
We have considered two variants of this framework, employing greedy and beam-search strategies, respectively.
{Whereas} the {greedy based} dive-and-fix algorithm {retains only the most promising augmented solution at each iteration}, the {beam-search enhanced variant retains multiple promising augmented solutions according to their potential future effect}, thereby enhancing its ability to {find high-quality solutions}.
Two key advantages of the proposed dive-and-fix algorithms that make them particularly suitable for solving large-scale pooling problems are as follows: 
(i) they only require solving \LP subproblems, each of which considers a single terminal; 
(ii) they are guaranteed to return a feasible solution for the pooling problem, while the beam-search enhanced variant typically yields high-quality solutions.
Through computational experiments on 84 benchmark SPP and 95 GPP instances, we have demonstrated that the greedy based dive-and-fix algorithm produces feasible solutions very rapidly, whereas its beam-search enhanced variant substantially improves solution quality while maintaining high computational efficiency.
Overall, the beam-search enhanced variant provides a favorable balance between solution quality and computational effort, compared with the direct use of the general-purpose global solver Gurobi and the two state-of-the-art algorithms proposed by \citet{Dey2015} and \citet{Alfaki2014}.

	\appendix
	\section{Summary of notation}
\label{appendix-notation}

\cref{tab:notation-tp} summarizes the notation used in the TP formulation, and its restriction and augmentation subproblems. 

\begin{table}[H]
	\centering
	\caption{Summary of notation.}
	\label{tab:notation-tp}
	\renewcommand{\arraystretch}{1.2}
	\resizebox{.8\textwidth}{!}{
	\begin{tabular}{p{0.25\textwidth} p{0.68\textwidth}}
		\toprule
		Symbol & Description \\
		\midrule
		\multicolumn{2}{l}{\textit{Index sets}} \\
		$G=(N,A)$ & Directed graph with node set $N$ and arc set $A$. \\
		$S$ & Set of source nodes. \\
		$P$ & Set of pool nodes. \\
		$T$ & Set of terminal nodes. \\
		$K$ & Set of attributes. \\
		$N_j^-$ & Set of in-neighbors of node $j\in N$. \\
		$N_j^+$ & Set of out-neighbors of node $j\in N$. \\
		$T_p$ & Set of terminal nodes reachable from pool $p\in P$. \\
		$S_t$ & Sources that have a path to terminal $t\in T$. \\
		$P_t$ & Set of pools that have a path to terminal $t\in T$. \\
		$C$ & Subset of terminals $C\subseteq T$. \\
		$S_C$ & Set of sources that have a path to at least one terminal in $C\subseteq T$. \\
		$P_C$ & Set of pools that have a path to at least one terminal in $C\subseteq T$. \\
		\addlinespace
		\hline
		\multicolumn{2}{l}{\textit{Parameters}} \\
		$u_j$ & Capacity of node $j \in N$. \\
		$u_{ij}$ & Capacity of arc $(i,\,j) \in A$. \\
		$\lambda_{sk}$ & Quality of attribute $k \in K$ at source $s \in S$. \\
		$\lambda_{tk}^{\min},\, \lambda_{tk}^{\max}$ & Quality thresholds for attribute $k \in K$ at terminal $t \in T$. \\
		$c_{ij}$ & Cost of arc $(i,\,j) \in A$. \\
		$\chi_{ij}$ & Equal to $1$ if $(i,\,j)\in A$ and $0$ otherwise. \\
		\addlinespace
		\hline
		\multicolumn{2}{l}{\textit{Variables}} \\
		$y_{ij}$ & Flow on arc $(i,j)\in A$. \\
		$x_{ip}^t$ & Flow on arc $(i,p)$ destined to terminal $t\in T$. \\
		$q_p^t$ & Proportion of total flow at pool $p\in P$ destined to terminal $t\in T$. \\
		\bottomrule
	\end{tabular}
	}
\end{table}

	\section{Other terminal-selection rules in \Cref*{alg:heuristic_no_sorted_mc}}
\label{appendix-df-comparison}

In \crosspdfCref{alg:heuristic_no_sorted_mc}, we use the best-objective rule in \crosspdfeqref{eq:bf}  (denoted by \tbldivingrule) for selecting the next terminal to augment.
In addition, we introduce three other terminal-selection rules below.

\medskip
\noindent
\textbf{Resource-adjusted objective rule (denoted by \tbldivingr).}
At each iteration, this rule selects a terminal by considering both its objective improvement and resource consumption; specifically, 
it selects the terminal with the smallest improvement per unit of resource consumption:
$$
\tau_{\min} \in \argmin_{\tau\in T\backslash C} \frac{o^{C,\tau}}{{e}^{\tau}+\epsilon}
$$
where
${e}^{\tau}:=\sum_{s \in S_{\tau}} (\sum_{p \in  P_{\tau}\cap N_s^+} \hat{x}^{\tau}_{sp} + \chi_{s\tau} \hat{y}_{s\tau})$ is the resource consumption associated with terminal $\tau$,
$(\hat{x}^{\tau},\hat{y}^{\tau})$ is an optimal solution of the augmentation subproblem
\crosspdfeqref{prob:pooling-TP-augmenting-LP}  with objective value  $o^{C,\tau}$, and
$\epsilon>0$ is a sufficiently small value, used to tackle the case $e^\tau =0$.

\medskip
\noindent
\textbf{One-shot best-objective rule (denoted by \tbldivingo).}
This rule determines the terminal ordering in a one-shot fashion, 
before the iterative augmentation process.
Specifically, it constructs an ordering
$(\tau_1,\ldots,\tau_{|T|})$ of $T$ such that
$$
    {o}^{\tau_1}
    \leq
    \cdots
    \leq
    {o}^{\tau_{|T|}},
$$
where we recall that ${o}^{\tau}$ is the optimal objective value of the single-terminal problem
\TPrestricted{$\{\tau\}$} for each $\tau\in T$.
The terminals are then processed sequentially according to this ordering.
This rule is also used in the construction heuristic algorithm of \cite{Alfaki2014}.

\medskip
\noindent
\textbf{One-shot resource-adjusted objective rule (denoted by \tbldivingor).}
This rule also determines the terminal ordering only once, 
before the iterative augmentation process, 
but orders them according to their single-terminal objective values per unit of resource consumption:
$$
\frac{{o}^{\tau_1}}{{e}^{\tau_1}+\epsilon}
\leq\cdots\leq
\frac{{o}^{\tau_{|T|}}}{{{e}^{\tau_{|T|}}+\epsilon}}.
$$ 

\begin{figure}[t]
    \centering
    \includegraphics[width=0.45\textwidth]
    {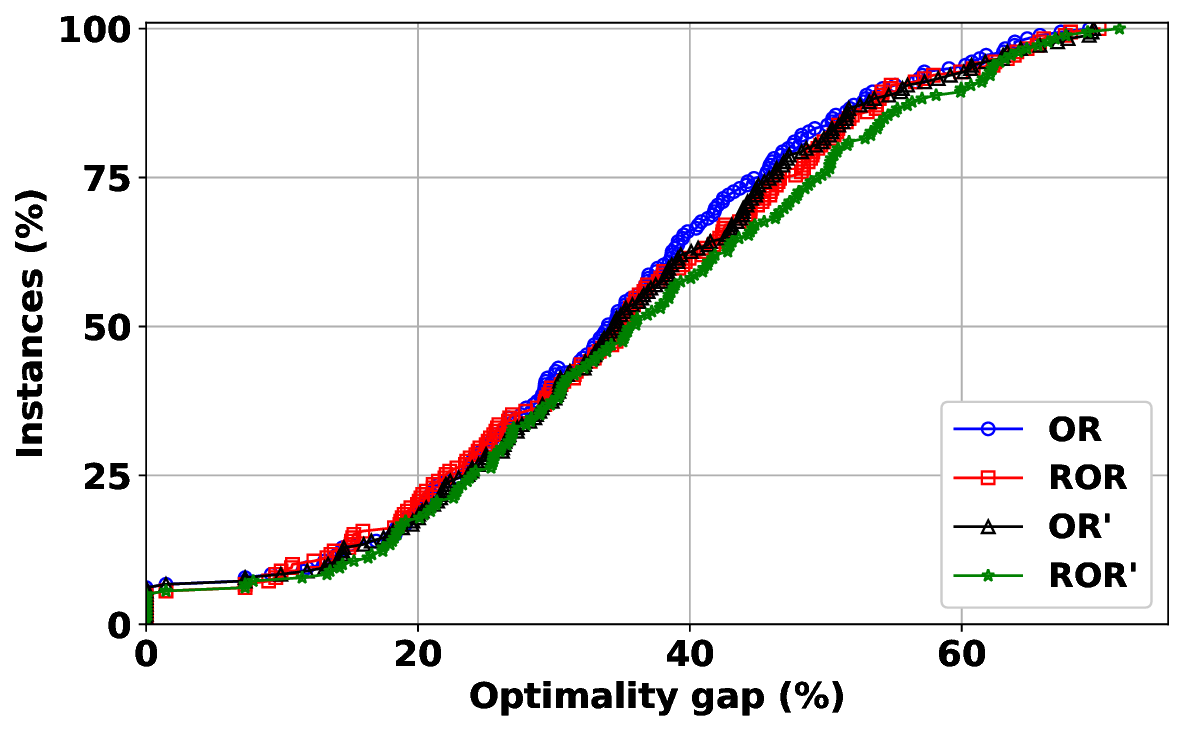}
    \caption{Performance profiles of the optimality gap returned by the proposed dive-and-fix algorithm with terminal-selection rules \tbldivingrule, \tbldivingr, \tbldivingo and \tbldivingor on both SPP and GPP instances.}
    \label{fig:rules}
\end{figure}

\Cref{fig:rules} plots the performance profiles of the optimality gaps returned by \crosspdfCref{alg:heuristic_no_sorted_mc} with the four rules on the SPP and GPP instances in
\crosspdfCref{instances}.
We observe that the blue-circle curve corresponding to the best-objective rule is generally higher than the curves corresponding to the other three rules.
This confirms that the best-objective rule can generally enable the dive-and-fix algorithm to find a better solution for the pooling problem. 

	\section{The construction heuristic algorithm of \cite{Alfaki2014}}
\label{appendix-nlp-comparison}

In this section,
we review the {construction heuristic algorithm in} \cite{Alfaki2014},
which {can be implemented using either the P or PQ formulation}.
According to the results reported by \cite{Alfaki2014}, the construction heuristic algorithm based on the PQ formulation outperforms the one based on the P formulation.
We therefore only present the one based on the PQ formulation.

We first present the PQ formulation \citep{Tawarmalani2002}.
Let $S_p\subseteq S$ be the set of sources that have a path to pool $p$ and 
{$P_s\subseteq P$ be the set of pools reachable from source $s$}. 
We use $y_{ij}$ to denote the total flow on arc $(i,j)\in A$, 
$z_{pj}^s$ to denote the flow on arc $(p,j)$ that originates from source $s\in S_p$, 
and $w_p^s$ to denote the proportion of the total flow through pool $p$ that originates from source $s\in S_p$. 
The PQ formulation for the pooling problem can be written as follows:
\begin{align}
	\tag{PQ}
	\label{prob:pooling-PQ0}
	 \min_{z,\,y,\,w}\ \left\{ \sum_{j\in P\cup T}\sum_{i\in N_j^-}c_{ij}y_{ij}:\ \eqref{cons:pq-source-pool-capacity}\text{--}\eqref{cons:pq-range-beta}\right\},
\end{align}
where 
\vspace{-0.5cm}
\begin{subequations}\label{prob:pooling-PQ-cons}
	\begin{align}
		& \sum_{j\in N_i^+}y_{ij}\leq u_i,~ \forall~i\in S\cup P, \label{cons:pq-source-pool-capacity}\\
		& \sum_{i\in N_t^-}y_{it}\leq u_t,~ \forall~t\in T, \label{cons:pq-terminal-capacity}\\
		& y_{ij}\leq u_{ij},~ \forall~j\in P\cup T,\ i\in N_j^-, \label{cons:pq-arc-capacity}\\
		& \sum_{i\in N_p^-\cap P_s}z_{ip}^s+\chi_{sp}y_{sp}=\sum_{j\in N_p^+}z_{pj}^s,~ \forall~p\in P,\ s\in S_p, \label{cons:pq-flow-equation}\\
		& \lambda_{tk}^{\min}\sum_{i\in N_t^-}y_{it}\leq \sum_{s\in S_t}\lambda_{sk}\sum_{p\in N_t^-\cap P_s}z_{pt}^s+\sum_{s\in S_t\cap N_t^-}\lambda_{sk}y_{st}\leq \lambda_{tk}^{\max}\sum_{i\in N_t^-}y_{it},~ \forall~t\in T,\ k\in K, \label{cons:pq-terminal-attributes-max}\\
		& z_{pj}^s=w_p^s y_{pj},~ \forall~p\in P,\ j\in N_p^+,\ s\in S_p, \label{cons:pq-z-f-beta-relation}\\
		& \sum_{s\in S_p}w_p^s=1,~ \forall~p\in P, \label{cons:pq-beta-sum}\\
		& z_{pj}^s\in\mathbb{R}_+,~ \forall~p\in P,\ j\in N_p^+,\ s\in S_p,\\ & y_{ij}\in\mathbb{R}_+,~ \forall~j\in P\cup T,\ i\in N_j^-, \label{cons:pq-range-zf}\\
		& w_p^s\in[0,1],~ \forall~p\in P,\ s\in S_p. \label{cons:pq-range-beta}
	\end{align}
\end{subequations}
The objective minimizes the total weight associated with routing the flows. 
Constraints \eqref{cons:pq-source-pool-capacity}--\eqref{cons:pq-arc-capacity} enforce the capacity restrictions on the nodes and arcs. 
Constraints \eqref{cons:pq-flow-equation} ensure the flow conservation at each pool $p$, where $\chi_{sp}=1$ if $(s,p)\in A$ and $\chi_{sp}=0$ otherwise.
Constraints \eqref{cons:pq-terminal-attributes-max} require the quality attributes at each terminal to be within the required thresholds. 
Constraints \eqref{cons:pq-z-f-beta-relation} ensure that the flow on arc $(p,j)$ times the proportion of the flow at pool $p$ originating from the source $s$ is equal to the flow on arc $(p,j) \in A$ originating from the source $s \in S_p$.
Constraints \eqref{cons:pq-beta-sum} enforce that at each pool, the sum of the proportions of the flow originated from the sources must be equal to one.

Next, we {present the PQ formulation based augmentation problem for incorporating a new terminal into the current solution}.
Suppose that $(\bar z^C,\bar y^C,\bar w^C)$ is a feasible solution of the problem \eqref{prob:pooling-PQ0} restricted on a terminal set $C\subseteq T$.
Following \citet{Alfaki2014}, the \NLP augmentation subproblem adds a new terminal $\tau\in T\backslash C$ 
by introducing incremental flow only on the arcs in $A_\tau:=\{(i,j)\in A: j \in P_\tau\cup\{\tau\}, i \in N^-_j\}$, while leaving the flow on all other arcs unchanged.
The PQ formulation based augmentation problem is formulated on the subgraph $G_{C\cup\{\tau\}}=(N_{C\cup\{\tau\}},A_{C\cup\{\tau\}})$ induced by the sources, pools, terminals and arcs associated with $C\cup\{\tau\}$, where
$N_{C\cup\{\tau\}}:=S_{C\cup\{\tau\}}\cup P_{C\cup\{\tau\}}\cup(C\cup\{\tau\})$ and $A_{C\cup\{\tau\}}:={\{(i,j)\in A:j\in P_{C\cup\{\tau\}}\cup(C\cup\{\tau\}),\ i\in N_j^-\}}$.
For notational convenience, we set $\bar{y}_{ij}:=0$ {for} $(i,j)\in A_{C\cup\{\tau\}}\backslash A_C$.
The PQ formulation based augmentation problem can be written as follows:
\vspace{-0.5cm}
\begin{align}\label{prob:augmenting-NLP}\tag{PQ$(C; \tau)$}
	\min_{z^{C\cup \{\tau\}},\,{y^{C\cup\{\tau\}}},\,w^{C\cup \{\tau\}}}\ \left\{ \sum_{j\in P_{C\cup\{\tau\}}\cup (C\cup\{\tau\})}\sum_{i\in N_j^-}c_{ij}y_{ij} :
	\eqref{cons:nlp-source-pool-cap}\text{--} \eqref{cons:nlp-range-q} \right\}, 
\end{align}
where 
\vspace{-0.5cm}
\begin{subequations}\label{prob:pooling-PQ-augmenting-cons}
	\begin{align}
		& {\sum_{j\in N_i^+\cap(P_{C\cup\{\tau\}}\cup (C\cup\{\tau\}))} y_{ij} \leq u_i},
		\qquad \forall~i\in S_\tau\cup P_\tau, \label{cons:nlp-source-pool-cap} \\
		& \sum_{i \in N_\tau^-} y_{i\tau} \leq u_\tau, \label{cons:nlp-terminal-cap} \\
		& \bar y_{ij} \le {y_{ij} \le u_{ij},~ \forall~j\in P_\tau\cup\{\tau\},\ i\in N_j^-}, \label{cons:nlp-arc-capacity}\\
		& \sum_{i \in N^-_p \cap P_s} z^s_{ip} + \chi_{sp} y_{sp} = \sum_{j \in N^+_p\cap\left(P_{C\cup\{\tau\}}\cup(C\cup\{\tau\})\right)} z^s_{pj}, ~ \forall~ p \in P_{C\cup\{\tau\}}, \ s \in S_p, \label{cons:nlp-x-conserve} \\
		& \lambda_{tk}^{\min} \sum_{i \in N_t^-} {y}_{it} \leq \sum_{s \in S_t} \lambda_{sk} \sum_{p \in N^-_t \cap P_s} z^s_{pt} + \sum_{s \in S_t \cap N^-_t} \lambda_{sk} {y}_{st} \leq \lambda_{tk}^{\max} \sum_{i \in N_t^-} {y}_{it}, ~ \forall~ t \in C\cup\{\tau\}, \ k \in K, \label{cons:nlp-quality} \\
		& z^s_{pj} = w^s_p y_{pj},~ \forall~ p \in P_{C\cup\{\tau\}}, \ j \in N_p^+\cap\left(P_{C\cup\{\tau\}}\cup(C\cup\{\tau\})\right), \ s \in S_p,
		\label{cons:nlp-x-q-y} \\
		& \sum_{s \in S_p} w^s_p = 1, ~ \forall~ p \in P_{C\cup\{\tau\}}, \label{cons:nlp-q-sum} \\
		& y_{ij}=\bar{y}_{ij},~ {\forall~(i,j)\in A_{C\cup\{\tau\}}\backslash A_\tau}, \label{cons:nlp-0-f}\\
		& z_{pj}^s \in \mathbb{R}_+, \ \forall \ p \in P_{C\cup\{\tau\}}, \ s \in S_p, \ j \in N_p^+\cap\left(P_{C\cup\{\tau\}}\cup(C\cup\{\tau\})\right), \label{cons:nlp-range-x} \\
		& y_{ij} \in \mathbb{R}_+, \ {\forall~(i,j)\in A_{C\cup\{\tau\}}}, \label{cons:nlp-range-y}\\
		& w_p^s \in [0,1] , \ \forall \ p \in P_{C\cup\{\tau\}}, \ s \in S_p. \label{cons:nlp-range-q}
	\end{align}
\end{subequations}
\vspace{-0.5cm}

Different from our proposed augmentation problem \crosspdfeqref{prob:pooling-TP-augmenting}
which is built on the subgraph $G_\tau$, 
the augmentation problem \eqref{prob:augmenting-NLP} is built on a larger subgraph $G_{C\cup\{\tau\}}$.
Moreover, due to constraints \eqref{cons:nlp-x-q-y}, 
the augmentation problem \eqref{prob:augmenting-NLP} is an \NLP problem. 
In contrast, our proposed augmentation problem \crosspdfeqref{prob:pooling-TP-augmenting} can be reformulated as an \LP problem, making it substantially more computationally tractable.

We then introduce the construction heuristic algorithm in \citet{Alfaki2014}.
Following \citet{Alfaki2014}, we first solve \eqref{prob:augmenting-NLP} with $C=\varnothing$ and $\bar y=\boldsymbol{0}$ for each terminal $\tau\in T$ to obtain its optimal value.
The terminals are ordered as
$T=\{\tau^1,\ldots,\tau^{|T|}\}$ such that
$o^{\tau^1}\leq\cdots\leq o^{\tau^{|T|}}$.
{The terminals are then considered sequentially according to this ordering.}
{After solving \eqref{prob:augmenting-NLP},}
we update the terminal subset $C\leftarrow {C\cup\{\tau\}}$ and the routing flow $\bar{y}\leftarrow \hat{y}^{C\cup\{\tau\}}$
where $(\hat{z}^{C\cup \{\tau\}}, \hat{y}^{C\cup\{\tau\}}, \hat{w}^{C\cup \{\tau\}})$ is an optimal solution of \eqref{prob:augmenting-NLP}.
The procedure is repeated until all terminals are considered.
\cref{alg:pq-construction} summarizes the overall procedure.
\begin{algorithm}[H]
	\AppendixFontSize
	\caption{The construction heuristic algorithm {of} \citet{Alfaki2014}}
	\label{alg:pq-construction}
	Solve \eqref{prob:augmenting-NLP} with $C=\varnothing$ and $\bar y=\boldsymbol{0}$ for each $\tau\in T$ to obtain its optimal objective value $o^\tau$\;
	Let $\{\tau^1,\ldots,\tau^{|T|}\}$ be such that $o^{\tau^1}\leq\cdots\leq o^{\tau^{|T|}}$\;
	Set $C\leftarrow\varnothing$, $\bar y\leftarrow\boldsymbol{0}$, and $o^*\leftarrow 0$\;
	\For{$\tau \in \{\tau^1,\ldots,\tau^{|T|}\}$}{
		Solve \eqref{prob:augmenting-NLP} to obtain an optimal solution $(\hat{z}^{C\cup \{\tau\}}, \hat{y}^{C\cup\{\tau\}}, \hat{w}^{C\cup \{\tau\}})$ with the objective value $o'$
		\;
		If ${o}' < o^* $,
		update $C\leftarrow {C\cup\{\tau\}}$, $\bar{y}\leftarrow \hat{y}^{C\cup\{\tau\}}$, and $ o^* \leftarrow o'$\; 
	}
	\Return $\bar{y}$  with objective value $o^*$\;
\end{algorithm}

	\bibliography{shorttitles,reference}

@article{Audet2000,
  title={A branch and cut algorithm for nonconvex quadratically constrained quadratic programming},
  author={Audet, Charles and Hansen, Pierre and Jaumard, Brigitte and Savard, Gilles},
  journal=MP,
  volume={87},
  number={1},
  pages={131--152},
  year={2000},
  publisher={Springer}
}

@article{Audet2004,
  title={Pooling problem: Alternate formulations and solution methods},
  author={Audet, Charles and Brimberg, Jack and Hansen, Pierre and Le Digabel, S{\'e}bastien and Mladenovi{\'c}, Nenad},
  journal=MS,
  volume={50},
  number={6},
  pages={761--776},
  year={2004},
  publisher={INFORMS}
}

@article{Alfaki2013Multi,
  title={A multi-commodity flow formulation for the generalized pooling problem},
  author={Alfaki, Mohammed and Haugland, Dag},
  journal=JGO,
  volume={56},
  number={3},
  pages={917--937},
  year={2013},
  publisher={Springer}
}

@article{Alfaki2014,
  title={A cost minimization heuristic for the pooling problem},
  author={Alfaki, Mohammed and Haugland, Dag},
  journal=AOR,
  volume={222},
  number={1},
  pages={73--87},
  year={2014},
  publisher={Springer}
}

@ARTICLE{Haverly1978,
  title = {Studies of the behavior of recursion for the pooling problem},
  author = {Haverly, C. A.},
  year = {1978},
  journal=ASB,
  volume = {25},
  pages = {19--28},
}

@article{Foulds1992,
  title={A bilinear approach to the pooling problem},
  author={Foulds, L. R. and Haugland, Dag and J{\"o}rnsten, Kurt},
  journal=OPT,
  volume={24},
  number={1--2},
  pages={165--180},
  year={1992}
}

@article{Boland2016,
  title={New multi-commodity flow formulations for the pooling problem},
  author={Boland, Natashia and Kalinowski, Thomas and Rigterink, Fabian},
  journal=JGO,
  volume={66},
  number={4},
  pages={669--710},
  year={2016},
  publisher={Springer}
}

@article{Alfaki2013,
  title={Strong formulations for the pooling problem},
  author={Alfaki, Mohammed and Haugland, Dag},
  journal=JGO,
  volume={56},
  number={3},
  pages={897--916},
  year={2013},
  publisher={Springer}
}

@book{Tawarmalani2002,
  title={Convexification and Global Optimization in Continuous and Mixed-Integer Nonlinear Programming: Theory, Algorithms, Software, and Applications},
  author={Tawarmalani, Mohit and Sahinidis, Nikolaos V.},
  series={Nonconvex Optimization and Its Applications},
  volume={65},
  publisher={Kluwer Academic Publishers},
  address={Dordrecht, The Netherlands},
  year={2002}
}

@article{Grothey2023,
  title={On the effectiveness of sequential linear programming for the pooling problem},
  author={Grothey, Andreas and McKinnon, Ken},
  journal=AOR,
  volume={322},
  number={2},
  pages={691--711},
  year={2023},
  publisher={Springer}
}

@article{Luedtke2020,
  title={Strong convex nonlinear relaxations of the pooling problem},
  author={Luedtke, James and D'Ambrosio, Claudia and Linderoth, Jeff and Schweiger, Jonas},
  journal=SJOP,
  volume={30},
  number={2},
  pages={1582--1609},
  year={2020},
  publisher={SIAM}
}

@article{Gupte2017,
  title={Relaxations and discretizations for the pooling problem},
  author={Gupte, Akshay and Ahmed, Shabbir and Dey, Santanu S and Cheon, Myun Seok},
  journal=JGO,
  volume={67},
  number={3},
  pages={631--669},
  year={2017},
  publisher={Springer}
}

@article{Meyer2006,
  title={Global optimization of a combinatorially complex generalized pooling problem},
  author={Meyer, Clifford A and Floudas, Christodoulos A},
  journal=AIChEJ,
  volume={52},
  number={3},
  pages={1027--1037},
  year={2006},
  publisher={Wiley Online Library}
}

@article{Misener2009,
  title = {Advances for the pooling problem: Modeling, global optimization, and computational studies},
  author = {Misener, Ruth and Floudas, Christodoulos A},
  year = {2009},
  journal=ACM,
  number = {1},
  pages = {3--22},
  volume = {8}
}

@ARTICLE{Baker1985,
  title = {Successive linear programming at {Exxon}},
  author = {Baker, Thomas E. and Lasdon, Leon S.},
  year = {1985},
  journal=MS,
  volume = {31},
  number = {3},
  pages = {264--274},
}

@ARTICLE{Galan1998,
  title = {Optimal design of distributed wastewater treatment networks},
  author = {Galan, B. and Grossmann, I. E.},
  year = {1998},
  journal=IECR,
  volume = {37},
  number = {10},
  pages = {4036--4048},
}

@ARTICLE{Misener2010,
  title = {Global optimization of large-scale generalized pooling problems: Quadratically constrained {MINLP} models},
  author = {Misener, Ruth and Floudas, Christodoulos A.},
  year = {2010},
  journal=IECR,
  volume = {49},
  number = {11},
  pages = {5424--5438},
}

@ARTICLE{Rios-Mercado2015,
  title = {Optimization problems in natural gas transportation systems: A state-of-the-art review},
  author = {{R{\'i}os-Mercado}, Roger Z. and {Borraz-S{\'a}nchez}, Conrado},
  year = {2015},
  journal=AE,
  volume = {147},
  pages = {536--555},
}

@ARTICLE{Romo2009,
  title = {Optimizing the {Norwegian} natural gas production and transport},
  author = {R{\o}mo, Frode and Tomasgard, Asgeir and Hellemo, Lars and Fodstad, Marte and Eidesen, Bj{\o}rgulf Haukelids{\ae}ter and Pedersen, Birger},
  year = {2009},
  journal = {Interfaces},
  volume = {39},
  number = {1},
  pages = {46--56},
}

@ARTICLE{Blom2014,
  title = {A decomposition-based heuristic for collaborative scheduling in a network of open-pit mines},
  author = {Blom, Michelle L. and Burt, Christina N. and Pearce, Adrian R. and Stuckey, Peter J.},
  year = {2014},
  journal=IJC,
  volume = {26},
  number = {4},
  pages = {658--676},
}

@ARTICLE{Boland2017,
  title = {A polynomially solvable case of the pooling problem},
  author = {Boland, Natashia and Kalinowski, Thomas and Rigterink, Fabian},
  year = {2017},
  journal=JGO,
  volume = {67},
  number = {3},
  pages = {621--630},
}

@ARTICLE{BenTal1994,
  title = {Global minimization by reducing the duality gap},
  author = {{Ben-Tal}, Aharon and Eiger, Gideon and Gershovitz, Vladimir},
  year = {1994},
  month = jan,
  journal=MP,
  volume = {63},
  number = {1--3},
  pages = {193--212},
  langid = {english}
}

@ARTICLE{Pham2009,
  title = {Convex hull discretization approach to the global optimization of pooling problems},
  author = {Pham, Viet and Laird, Carl and {El-Halwagi}, Mahmoud},
  year = {2009},
  journal=IECR,
  volume = {48},
  number = {4},
  pages = {1973--1979},
}

@ARTICLE{Dey2015,
  title = {Analysis of {MILP} techniques for the pooling problem},
  author = {Dey, Santanu S. and Gupte, Akshay},
  year = {2015},
  journal=OR,
  volume = {63},
  number = {2},
  pages = {412--427},
}

@ARTICLE{Castro2023,
  title = {Global optimization of {QCP}s using {MIP} relaxations with a base-2 logarithmic partitioning scheme},
  author = {Castro, Pedro M.},
  year = {2023},
  journal=IECR,
  volume = {62},
  number = {28},
  pages = {11053--11066}
}

@ARTICLE{Floudas1990a,
  title = {A decomposition strategy for global optimum search in the pooling problem},
  author = {Floudas, Christodoulos A. and Aggarwal, Avanish},
  year = {1990},
  journal=ORSAJC,
  volume = {2},
  number = {3},
  pages = {225--235},
}

@ARTICLE{Misener2011,
  title = {{APOGEE}: Global optimization of standard, generalized, and extended pooling problems via linear and logarithmic partitioning schemes},
  author = {Misener, Ruth and Thompson, Jeffrey P. and Floudas, Christodoulos A.},
  year = {2011},
  journal=CCE,
  volume = {35},
  number = {5},
  pages = {876--892}
}

@inproceedings{Lasdon1990,
  title={The relationship between distributive recursion and successive linear programming in refining production planning models},
  author={Lasdon, Leon S. and Joffe, Basil},
  booktitle={Proceedings of the National Petroleum Refiners Association Computer Conference},
  address={Seattle, WA},
  year={1990}
}

@ARTICLE{Adhya1999,
  title = {A {Lagrangian} approach to the pooling problem},
  author = {Adhya, Nilanjan and Tawarmalani, Mohit and Sahinidis, Nikolaos V.},
  year = {1999},
  month = may,
  journal=IECR,
  volume = {38},
  number = {5},
  pages = {1956--1972},
  langid = {english}
}

@book{Russell2010,
  title={Artificial Intelligence: A Modern Approach},
  author={Russell, Stuart J. and Norvig, Peter},
  edition={3rd},
  publisher={Pearson Education},
  address={Upper Saddle River, NJ},
  year={2010}
}

@article{SabuncuogluBayiz1999,
  title={Job shop scheduling with beam search},
  author={Sabuncuoglu, Ihsan and Bayiz, Mehmet},
  journal=EJOR,
  volume={118},
  number={2},
  pages={390--412},
  year={1999},
}

@article{Akeb2009,
  title={A beam search algorithm for the circular packing problem},
  author={Akeb, Hakim and Hifi, Mhand and M'Hallah, Rym},
  journal=COR,
  volume={36},
  number={5},
  pages={1513--1528},
  year={2009},
  publisher={Elsevier}
}

@article{Sanghikian2026,
  title={A heuristic algorithm based on beam search and iterated local search for the maritime inventory routing problem},
  author={Sanghikian, Nathalie and Meirelles, Rafael and Subramanian, Anand and Martinelli, Rafael},
  journal=COR,
  volume={188},
  pages={107347},
  year={2026},
}

@article{Mcwilliams2012,
  title={A beam search heuristics to solve the parcel hub scheduling problem},
  journal=CIE,
  volume={62},
  number={4},
  pages={1080--1092},
  year={2012},
  author={Douglas L. McWilliams and Maranda E. McBride},
}

@article{Araya2014,
  title={A beam search approach to the container loading problem},
  author={Araya, Ignacio and Riff, M-C},
  journal=COR,
  volume={43},
  pages={100--107},
  year={2014},
  publisher={Elsevier}
}

@article{Ceccon2022,
  title={Solving the pooling problem at scale with extensible solver {GALINI}},
  author={Ceccon, Francesco and Misener, Ruth},
  journal=CCE,
  volume={159},
  pages={107660},
  year={2022}
}

@inproceedings{Xiang2026,
  author={Xiang, Ke-Ni and Wei, Zhi-Wei and Sun, Xin and Wang, Yan-Ru and Cao, Yan-Ming and Chen, Wei-Kun and Dai, Yu-Hong},
  title={A dive-and-fix approach for large-scale pooling problems},
  booktitle={2026 INFORMS Optimization Society Conference (IOS2026)},
  year={2026},
}

@article{Achterberg2020,
  author={Achterberg, Tobias and Bixby, Robert E and Gu, Zonghao and Rothberg, Edward and Weninger, Dieter},
  journal=IJC,
  month={nov},
  number={2},
  pages={473--506},
  publisher={INFORMS},
  title={Presolve reductions in mixed integer programming},
  volume={32},
  year={2020}
}

@article{Jalilian2026,
  title={Improved rank-one-based relaxations and bound tightening techniques for the pooling problem},
  author={Jalilian, Mosayeb and Kocuk, Burak},
  journal=OE,
  volume={27},
  number={1},
  pages={317--367},
  year={2026},
  publisher={Springer}
}

@string{AOR="Ann. Oper. Res."}

@string{OR="Oper. Res."}

@string{MP="Math. Program."}

@string{SJOP="SIAM J. Optim."}

@string{MS="Manag. Sci."}

@string{EJOR="Eur. J. Oper. Res."}

@string{IJC="INFORMS J. Comput."}

@string{COR="Comput. Oper. Res."}

@string{JGO="J. Global Optim."}

@string{IECR="Ind. Eng. Chem. Res."}

@string{AE="Appl. Energy"}

@string{CCE="Comput. Chem. Eng."}

@string{OE="Optim. Eng."}

@string{ASB="ACM SIGMAP Bull."}

@string{ORSAJC="ORSA J. Comput."}

@string{ACM="Appl. Comput. Math."}

@string{AIChEJ="AIChE J."}

@string{OPT="Optimization"}

@string{CIE="Comput. Ind. Eng."}

\end{document}